\documentclass[reqno]{amsart}
\usepackage[utf8]{inputenc}
\usepackage{times}

\usepackage{times}
\usepackage[margin=1.3in]{geometry}

\usepackage{amsmath, amsfonts, amssymb, amsthm, mathtools}
\usepackage{wasysym}
\usepackage{mathrsfs}
\usepackage{bbm}
\usepackage{bm}
\usepackage{stmaryrd}
\usepackage{tensor}
\usepackage[h]{esvect}
\usepackage{calligra}
\usepackage{xcolor} 
\definecolor{darkergreen}{RGB}{0,110,0}

\usepackage{tikz-cd}
\usetikzlibrary{matrix}
\usepackage[all]{xy}

\usepackage{graphicx}
\usepackage{epstopdf}
\usepackage[export]{adjustbox}
\usepackage{caption}
\usepackage{subcaption}
\usepackage{pict2e}

\usepackage{pifont}
\usepackage{csquotes}
\usepackage{halloweenmath}

\usepackage[linktocpage]{hyperref}
\hypersetup{
    colorlinks=true,
    linkcolor=blue,
    citecolor=blue,      
    urlcolor=blue,
}

\newtheorem{theorem}{Theorem}
\newtheorem{proposition}[theorem]{Proposition}
\newtheorem{lemma}[theorem]{Lemma}

\newtheorem{question}[theorem]{Question}
\newtheorem{remark}[theorem]{Remark}

\theoremstyle{definition}
\newtheorem{definition}[theorem]{Definition}
\newtheorem{example}[theorem]{Example}

\numberwithin{equation}{section}
\numberwithin{theorem}{section}

\usepackage[english]{babel}
\usepackage{enumitem}

\usepackage{hyphenat}

\usepackage[backend=bibtex,style=alphabetic,maxalphanames=4,maxnames=4]{biblatex}

\renewbibmacro{in:}{}

\DeclareMathOperator{\Hom}{\mathscr{H}\text{\kern -3pt {\calligra\large om}}\,}
\DeclareDelimFormat[bib,biblist]{nametitledelim}{\addcomma\space}

\DeclareFieldFormat*{title}{\mkbibitalic{#1}\addcomma}
\DeclareFieldFormat*{journaltitle}{#1}
\DeclareFieldFormat*{volume}{\mkbibbold{#1}}
\DeclareFieldFormat{pages}{#1}
\DeclareFieldFormat[misc]{date}{preprint {#1}}
\DeclareFieldFormat{mr}{%
  MR\addcolon\space
  \ifhyperref
    {\href{http://www.ams.org/mathscinet-getitem?mr=MR#1}{\nolinkurl{#1}}}
    {\nolinkurl{#1}}}
    
\AtEveryBibitem{
  \clearfield{url}
  \clearfield{number}
  \clearfield{doi}
  \clearfield{issn}
  \clearfield{isbn}
  \clearfield{eprintclass}
}
\AtEveryBibitem{\ifentrytype{book}{\clearfield{pages}}{}}

\makeatletter
\def\namedlabel#1#2{\begingroup
    #2%
    \def\@currentlabel{#2}%
    \phantomsection\label{#1}\endgroup
}

\usepackage{fancyhdr}
\newcommand{\C}{\mathbb{C}}

\newcommand{\R}{\mathbb{R}}
\newcommand{\Z}{\mathbb{Z}}

\newcommand{\be}{\begin{enumerate}}
\newcommand{\ee}{\end{enumerate}}

\bibliography{note}

\author{Roman Krutowski}

\begin{document}
\title{On commutativity of the pair-of-pants product in Floer theory}
\maketitle
\begin{abstract}
In this work, we study the question of commutativity of the pair-of-pants products in Floer cohomology.  On a monotone or a Calabi--Yau manifold, we show that the ring of iterates of fixed point Floer cohomology $\oplus_{k\ge1}HF^*(\varphi^k)$ is always commutative, allowing one to use the associated variety via the Proj construction in the context of the intrinsic mirror symmetry program of Gross and Siebert. Furthermore, we show that the failure of commutativity of the pair-of-pants product for two Hamiltonian diffeomorphisms is measured by the Seidel element of the commutator loop. Finally, we find a pair of Hamiltonian diffeomorphisms with disjoint supports that, in the space of pairs of commuting Hamiltonian diffeomorphisms, cannot be connected to the trivial one. This work is done with significant input from large language models.
\end{abstract}

\section{Introduction}

It is well-known that Hamiltonian Floer cohomology for a given Hamiltonian function on a symplectic manifold, or alternatively symplectic cohomology of a Liouville domain, is a graded commutative ring \cite{PSS, seidel2014}. However, for the pair-of-pants product with inputs corresponding to two different \emph{commuting} Hamiltonian diffeomorphisms, or any symplectomorphisms, the commutativity of the product is not guaranteed, although naively one might expect it to hold. In this paper, we obtain several results around this question, motivated by the intrinsic mirror symmetry program of Gross and Siebert. We also use these results to obtain dynamical applications focused on pairs of Hamiltonian diffeomorphisms with disjoint supports.

\subsection{Ring of iterates in the context of mirror symmetry.} The \emph{ring of iterates}
\begin{equation}
    R_{\varphi}= \bigoplus_{k \ge 1}HF^*(\varphi^k)
\end{equation}
for a given symplectomorphism $\varphi$ on a symplectic manifold $(M, \omega)$ plays a key role in the intrinsic mirror symmetry program of Gross and Siebert \cite{GS2011, GHS2022, GS2026}. According to the conjecture of Perutz and Siebert, its degree $0$ part is expected to be isomorphic to the Gross-Siebert mirror ring, whenever $\varphi$ arises as the monodromy of a maximally unipotent degeneration of Calabi--Yau manifolds. Therefore, under these circumstances, the commutativity of this ring was expected. However, in the most general case, there is no consensus in the literature regarding the commutativity of this ring, and the discussion in \cite[Remark 3.4]{pascaleff2024} suggests that counterexamples might exist. On the other hand, in \cite[Section 2.4]{jeffs2026fixed} it is suggested that the commutativity of this ring is folklore.

Of particular interest here is the example of \cite{aldizaslow2006} of a Lagrangian submanifold $L=\{\psi=0\}$ in $\mathbb{T}_{\theta, \psi}^2$ and a symplectomorphism $\varphi$ acting on it via $(\theta, \psi) \mapsto (\theta+\theta_0, \psi+3\theta)$ for which the ring
\begin{equation}
    R^L_\varphi=\bigoplus_{k \ge 1} HF^*(L, \varphi^k(L))
\end{equation}
is in fact isomorphic to the quotient of the Sklyanin algebra depending on the real parameter $\theta_0 \in \mathbb{R}$ by a certain central element of degree $3$. This algebra is non-commutative, and the center is trivial whenever $\theta_0 \in \mathbb{R}\setminus \mathbb{Q}$. It is also immediate that $R_\varphi$ vanishes for irrational $\theta_0$ since there are no fixed points for irrational twists. This shows that the open-string analog of the ring of iterates in general fails to be commutative. This served in the community as a hint of potential non-commutativity in the closed string case.

However, the following result of ours shows that the ring of iterates is commutative.

\begin{theorem}[=Theorem~\ref{theorem: iterates-commutative}]\label{thm: ring-of-iterates-intro}
    For $(M, \omega)$ a closed Calabi--Yau or a positively monotone symplectic manifold and a symplectic diffeomorphism $\varphi \in \operatorname{Symp}(M, \omega)$, the ring of iterates $R_\varphi$ is graded commutative.
\end{theorem}

In particular, this settles one of the assumptions in the recent work of Bai and Haney \cite{baihaney2026intrinsic}, which allows one to implement the intrinsic homological mirror symmetry on the $A$-side. Specifically, Bai and Haney \cite[Theorem 0.2]{baihaney2026intrinsic} show that there is an $A_\infty$-functor from the (completed) category of perfect modules over $\operatorname{Proj}(R_\varphi)$ to the Fukaya category of a generic fiber in the maximally unipotent degeneration, which is a quasi-equivalence onto its image. 

We note that in \cite[Section 7]{baihaney2026intrinsic} Theorem~\ref{thm: ring-of-iterates-intro} is proved in the presence of a real involution and under further assumptions. In addition, \cite[Proposition 1.19]{baihaney2026intrinsic} shows that the appropriate version of the closed-open map
\begin{equation}
    \mathcal{CO} \colon \bigoplus_{k \ge 1} HF^0(\varphi^k) \to \bigoplus_{k \ge 1}HF^0(L, \varphi^k(L)) 
\end{equation}
is an isomorphism if $L$ is a Lagrangian tropical section for a Calabi--Yau manifold in a maximally unipotent degeneration. This contrasts with the example of \cite{aldizaslow2006}, where by our earlier discussion the closed-open map is not an isomorphism by Theorem~\ref{thm: ring-of-iterates-intro}. These observations make pairs $(\varphi, L)$ arising from such degenerations, which include Batyrev--Borisov degenerations \cite{BB96}, particularly special as their Lagrangian rings of iterates are always commutative, at least in degree $0$.
\begin{remark}
    Via direct computations, one may check that for rational $\theta_0 \in \mathbb{Q}$ the image of $R_\varphi$ is a maximal commutative ring, and can be defined as a certain \emph{twisted center} for an automorphism of the algebra $R^L_\varphi=\bigoplus_{k \ge 1}HF^0(L, \varphi^k(L))$. 
\end{remark}

\smallskip
\subsection{Pair-of-pants product for Hamiltonian diffeomorphisms.}
Motivated by Theorem~\ref{thm: ring-of-iterates-intro}, we study the question of measuring the failure of commutativity of the pair-of-pants product for a pair of commuting symplectomorphisms $\varphi, \psi \in \operatorname{Symp}(M, \omega)$, and here we focus on the case when both of them are Hamiltonian diffeomorphisms: $\varphi=\varphi_H,\, \psi=\varphi_G$ for some Hamiltonian functions $H, G \in C^\infty(M)$. Consider the class $\gamma \in \pi_1(\operatorname{Ham}(M))$ of the \emph{commutator loop}
\begin{equation}
    \gamma=[\varphi_H^t, \varphi_G^t], \, t\in [0,1].
\end{equation}
We prove the following theorem, whose precise statement is given in Section~\ref{section: seidel-representation-commutativity}.
\begin{theorem}[=Theorem~\ref{theorem: measuring commutativity of pair-of-pants}]\label{thm: failure-of-commutativity}
    The failure of commutativity of the pair-of-pants product in Hamiltonian Floer cohomology
    \begin{equation}
        HF^*(H) \otimes HF^*(G) \to HF^*(H \#G),
    \end{equation}
    and in fixed point Floer cohomology
    \begin{equation}
        \mu_{\varphi_H, \varphi_G} \colon HF^*(\varphi_H) \otimes HF^*(\varphi_G) \to HF^*(\varphi_H\varphi_G)
    \end{equation}
    is measured by the \emph{Seidel element} $\mathcal{S}(\gamma)$ of the commutator loop $\gamma$. In particular, for any $a \in HF^*(\varphi_H), \, b \in HF^*(\varphi_G)$
    \begin{equation}
        \mu_{\varphi_H, \varphi_G}(a,b)=(-1)^{|a||b|}\mathcal{S}(\gamma)\mu_{\varphi_G, \varphi_H}(b,a).
    \end{equation}
\end{theorem}

Commuting symplectomorphisms in greater generality were considered by Tonkonog \cite{tonkonog2015}, and he obtained the so-called \emph{elliptic relation} for super-traces of actions of the two symplectomorphisms on corresponding fixed point Floer cohomology via conjugation. Theorem~\ref{thm: failure-of-commutativity} should remain valid for an arbitrary pair of commuting isotopic symplectomorphisms, as one can also define the Seidel element in this case; see \cite[Remark 2.5]{tonkonog2015}. 

\begin{remark}
    We note that both Theorem~\ref{thm: ring-of-iterates-intro} and Theorem~\ref{thm: failure-of-commutativity} should hold in greater generality, and the package of \cite{bai2026integral} should be already sufficient to prove the appropriate variants of these statements for a general closed symplectic manifold $(M, \omega)$. Since the main applications of interest for us appear in the Calabi--Yau or monotone case, we refrain from working in such a general setup.
\end{remark}

\subsection{Hamiltonian diffeomorphisms with disjoint supports.}

Diffeomorphisms with disjoint supports play a key role in smooth dynamics, and their importance goes back to the work of Banyaga \cite{banyaga1997}. In the symplectic literature \cite{Polterovich2014, HRS2016dynamical, ganortanny2023}, it is common to consider Hamiltonian diffeomorphisms $\varphi_H, \varphi_G$ with disjoint supports in the stronger sense, namely requiring that not only 
\begin{equation}
    \operatorname{supp}(\varphi_H) \cap \operatorname{supp}(\varphi_G) = \emptyset,
\end{equation}
but furthermore requiring that 
\begin{equation}
    \operatorname{supp}(H) \cap \operatorname{supp}(G) =\emptyset .
\end{equation}
In this work we focus on the first, more classical dynamical notion, and ask the following

\begin{question}
    Let $\varphi_H$ and $\varphi_G$ be two Hamiltnian diffeomorphisms \emph{with disjoint supports} for some functions $H,G \in C^{\infty}([0,1]\times M)$ on a symplectic manifold $(M, \omega)$. Does there necessarily exist an isotopy from the pair $(\varphi_H, \varphi_G)$ to the pair $(\operatorname{Id}, \operatorname{Id})$ in $\operatorname{Ham}(M)^2$ through Hamiltonian diffeomorphisms with disjoint supports, or at least through commuting diffeomorphisms?
\end{question}

We answer this question in the negative, using the failure of the commutativity of the product in Floer cohomology as an obstruction, or rather the nontriviality of the class $ \gamma\in \pi_1(\operatorname{Ham}(M))$ of the commutator loop. 

\begin{theorem}[=Theorem~\ref{theorem: existence of diffeo with disjoint supports not isotopic to identity}]
    There exists a pair of Hamiltonian diffeomorphisms $(\varphi_H, \varphi_G)$ on
    $M=S^2 \times \mathbb{T}^2 \times \mathbb{T}^2$ 
    which does not belong to the connected component of the identity in the space of pairs of commuting Hamiltonian diffeomorphisms.
\end{theorem}

We raise the following question.

\begin{question}\label{question: with-vanishing-pi1}
    Does there exist a pair of Hamiltonian diffeomorphisms with disjoint supports (or simply two commuting ones) on a symplectic manifold $M$ whose commutator loop vanishes in $\pi_1(\operatorname{Ham}(M))$, which can not be connected to the trivial pair through commuting Hamiltonian diffeomorphisms?
\end{question}
The connected components of the spaces of commuting tuples in a connected topological group $G$ are a classical object of study in dynamics; see \cite{BFM2002, navas2014, BEB2016, EBN2025, FHP2007actions, FHP2007actionss2}. In particular, for $G$ a compact Lie group, the connected components of the space of commuting pairs and triples are fully classified in \cite{BFM2002}.
For $C^1$-diffeomorphisms of the interval $[0,1]$, it is known that the space of commuting pairs is path-connected by a result of Navas \cite{navas2014}, whereas for $ C^\infty$-diffeomorphisms the corresponding space is only known to be connected by the theorem of Bonatti and Eynard-Bontemps \cite{BEB2016}; see also \cite{EBN2025} for related results on diffeomorphisms of the circle under various regularity assumptions. In higher dimensions, even less is known, and it is still an open question to describe connected components of commuting pairs of homeomorphisms $\operatorname{Homeo}_0(\mathbb{R}^2)$ of $\mathbb{R}^2$ \cite[Question 5.1]{nariman2025problem}. This question does not seem to be addressed in the case of Hamiltonian diffeomorphisms of symplectic manifolds, and it would be interesting to see whether there are any finer invariants, besides the class of the commutator loop in $\pi_1(\operatorname{Ham}(M))$, that can distinguish connected components of the space $\operatorname{Hom}(\mathbb{Z}^2, \operatorname{Ham}(M))$. In the smooth category, Franks-Handel-Parwani \cite{FHP2007actionss2} showed any representation of a finitely generated abelian group into $\operatorname{Diff}(S)$ has a subgroup of index at most $2$ all of whose elements have a common fixed point. The invariant that they use to determine whether one has to pass to the index $2$ subgroup is also the class of the commutator loop in $\pi_1(\operatorname{Diff}(S^2)) \cong \Z/2\Z$.
In the case of a surface $S$ of genus at least $2$, the same group of authors \cite{FHP2007actions} prove the analogous result without the need to pass to an index $2$ subgroup (note that in this case $\pi_1(\operatorname{Diff}(S))$ is trivial). Handel \cite{Handel1992commuting} even earlier used this invariant to study common fixed points of commuting homeomorphisms of $S^2$. We also refer the reader to the following works in which this invariant (or an equivalent one) plays a key role \cite{calegari2004circular, BCFM2013points, bustamante2024rotation}.

\bigskip
\emph{Acknowledgement.} The author is grateful to Yuan Yao, whose questions instigated this project. The author also benefited from conversations with Denis Auroux, Shaoyun Bai, Dylan Cant, Sebastian Haney, and James Pascaleff about this subject during the Program on Lagrangian Floer Theory and Applications at CMSA. The author separately thanks both Shaoyun Bai and Yuan Yao for discussions related to dynamical implications of the noncommutativity results for the pair-of-pants product. We also thank Leonid Polterovich for helpful comments regarding an earlier draft of this work.

\bigskip
\emph{AI Disclosure:} The author used large language models (LLMs) for several major aspects of this work. Initially, the author anticipated the LLM to produce a counterexample to Theorem~\ref{thm: ring-of-iterates-intro}; instead, it produced an initial draft of its proof. The author wrote down this argument, while making an effort to provide a good-quality exposition of the argument. During this work, other natural questions regarding commutativity arose, and the author used preliminary computations provided by an LLM to make the right conjecture for Theorem~\ref{thm: failure-of-commutativity}. Finally, the dynamical application was obtained through several discussions with an LLM after the author provided a description of an example that the author expected to work. We proposed a preliminary construction of a pair of Hamiltonian diffeomorphisms on $S^2 \times \mathbb{T}^2$, and the crucial input of an LLM was to suggest lifting the construction to $S^2 \times \mathbb{T}^2 \times \mathbb{T}^2$. We also used LLMs to search the literature and proofread the earlier version of the text. All the writing is that of the author.

\section{Ring of iterates is commutative}\label{section: ring of iterates proof}

Let $(M, \omega)$ be a closed symplectic Calabi--Yau manifold, or a closed positively monotone symplectic manifold, i.e.,  $\omega(A)=\kappa c_1(A)$ for some fixed $\kappa>0$ and any $A\in \pi_2(M)$. We set $N\ge 0$ to be the minimal Chern number. Let $\varphi \in \operatorname{Symp}(M, \omega)$ be a symplectomorphism such that all of its powers are nondegenerate. 

We set
\begin{equation}
M_{\varphi, k}= \mathbb{R} \times M/ (t, x) \sim (t+k, \varphi^k(x)).
\end{equation}
In the special case $k=1$ we also use the notation $M_\varphi=M_{\varphi, 1}$. We observe that $$M_{\varphi, k} \cong \mathbb{R}/k\mathbb{Z} \times_{\mathbb{R}/\mathbb{Z}} M_{\varphi}$$ with diffeomorphism given by 
$$[t, x]_k \mapsto (t, [t, x]_1).$$
We recall that the fixed point Floer cohomology can be defined as the cohomology of a graded cochain complex
$$CF^*(\varphi^k)=\bigoplus_{x \in \operatorname{Fix}(\varphi^k)} \Lambda \otimes |o_{x}|,$$
over the Novikov ring over the ground ring $\Bbbk$ 
\begin{gather}
    \Lambda=\{\sum_{\lambda \in \R} a_\lambda T^{\lambda} \mid a_\lambda\in \Bbbk, \lambda \to +\infty , \\ \#\{\lambda \le c \colon \, a_\lambda\neq 0\}< \infty \text{ for any }c\in \R \} \nonumber
\end{gather} with differential given by the weighted count of sections of the standard symplectic fibration 
$$\pi_k \colon \mathbb{R}_s \times M_{\varphi, k} \to \mathbb{R} \times \mathbb{R}/k \mathbb{Z}$$
which are solutions to the Floer equation for an appropriate choice of Floer data. We point out that an orientation line $o_x$ for $x \in \operatorname{Fix}(\varphi^k)$ has a natural $\Z/2\Z$-grading provided by the sign of
\begin{equation}
    \operatorname{det}(\operatorname{Id}-d\varphi^k(x)).
\end{equation}
This grading lifts to a $\mathbb{Z}$-grading in the Calabi--Yau case under the assumption that $\varphi$ is a graded symplectomorphism in the sense of \cite[Section 2b]{seidel2000graded}. If $M$ is simply connected, it lifts to a $\Z/2N\Z$-grading \cite[Lemma 2.6]{seidel2000graded}.  If $\varphi$ is Hamiltonian, then there is a lift to the $\Z/2N\Z$-grading on the component of the complex corresponding to contractible loops, while the remaining components provide acyclic subcomplexes. We assume one of these gradings moving forward.

We also recall that there are product operations
\begin{equation}
\mu^{a, b} \colon HF^*(\varphi^a) \otimes HF^*(\varphi^b) \to HF(\varphi^{a+b})
\end{equation}
given by counting sections of the fibration
\begin{equation}
\pi_{a,b} \colon E_{a, b} \to \mathbb{C}P^1 \setminus \{-1, 1, \infty\} 
\end{equation}
given by the pullback of $\pi_1$ along $f_{a,b} \colon \mathbb{C}P^1 \setminus\{-1, 1, \infty\} \to \mathbb{C}^* \cong \mathbb{R} \times \mathbb{R}/\mathbb{Z}$ with $$f_{a,b}(z)=(1-z)^a(1+z)^b.$$

We consider the following three families of automorphisms of our mapping tori:
\begin{gather}
\tau^{t_0}_k \colon M_{\varphi, k} \to M_{\varphi, k}, \quad [t, x]_{k} \mapsto [t+t_0, x]_k; \\
\Phi_k \colon M_{\varphi, k} \to M_{\varphi, k}, \quad [t, x]_{k} \mapsto [t, \varphi(x)]_k; \\
\rho_k \colon M_{\varphi, k} \to M_{\varphi, k}, \quad [t, x]_{k} \mapsto [t+1, \varphi(x)]_k.
\end{gather}
An automorphism $G$ of a symplectic mapping torus, associated with a rotation and a symplectomorphism of $M$ commuting with $\varphi^k$, induces a map $G_*$ on fixed point Floer cohomology via
\begin{equation}
CF^*(\varphi^k; J) \xrightarrow{c(J \to G_*J)}CF^*(\varphi^k; G_*J)\xrightarrow{G_{\#}} CF^*(\varphi^k; J),
\end{equation}
where $G_{\#}$ is the map induced by pulling back the almost complex structure along $G$, and $c(J \to G_*J)$ denotes the continuation map corresponding to any path between $G_*J$ and $J$ in the space of compatible almost complex structures.

\begin{proposition}\label{proposition: elementary-properties}
The following identities hold for the maps on fixed point Floer cohomology
\begin{enumerate}
\item[\namedlabel{prty-1}{(P1)}] $(\tau_k^{t_0})_*=\operatorname{Id}=(\rho_k)_*^k$ for an arbitrary $t_0 \in \mathbb{R}$, and $$(\rho_k)_*=(\tau_k^1 \circ \Phi_k)_*= (\Phi_k)_*$$ for any $k \in \mathbb{Z}_{\ge 1}$;
\item[\namedlabel{prty-2}{(P2)}] $(\Phi_{a+b})_*\mu^{a,b}([x], [y])=\mu^{a,b}((\Phi_a)_*[x], (\Phi_b)_*[y] )$ for any two generators $[x] \in o_{x}, [y] \in o_{y}$ for arbitrary $x \in \operatorname{Fix}(\varphi^a)$ and $y \in \operatorname{Fix}(\varphi^b)$;
\item[\namedlabel{prty-3}{(P3)}]  $\mu^{b,a}([y], [x])=(-1)^{|y||x|} (\rho_{a+b}^a)_*\mu^{a, b}([x], [y])$ two generators $[x] \in o_{x}, [y] \in o_{y}$ for arbitrary $x \in \operatorname{Fix}(\varphi^a)$ and $y \in \operatorname{Fix}(\varphi^b)$.
\end{enumerate}
\end{proposition}

\begin{proof}
    It follows from Lemmas~\ref{lemma:1}, \ref{lemma:2}, \ref{lemma:3}.
\end{proof}
Section~\ref{section: proof} is devoted to the proof of these properties, and here we briefly comment on the proofs. The proof of the first statement is given by a familiar homotopy arising in the BV operator formalism for Hamiltonian Floer homology \cite[Section 4]{seidel2014}, \cite[Section 2]{abouzaid2015}. To prove the second property, one pulls back the map induced by $\Phi_1$ on $M_{\varphi}$ to $E_{a,b}$, and utilizes the independence of the product operations with respect to the choices of Floer data. To prove the last property, one considers the ``swapping" of the inputs map on the pair of pants (in particular, this is how one illustrates that for $a=b=1$ the product is commutative up to the standard involution on $HF^*(\varphi^2)$, see \cite[Eq. (2.36)]{seidel2015equivariant}).

We notice that Proposition~\ref{proposition: elementary-properties} shows that $R_\varphi =\bigoplus_{k \ge 1}HF^*(\varphi^k)$ is the positive part of a \emph{graded crossed $\mathbb{Z}$-algebra} in the sense of Turaev \cite[Section 3.2]{Turaev99}. Our main theorem now follows, as any graded crossed $\mathbb{Z}$-algebra is graded commutative, which is worked out below.

\begin{theorem}\label{theorem: iterates-commutative}
The ring $R_\varphi$ is graded commutative.
\end{theorem}
\begin{proof}
Let us pick arbitrary $a,b \in \mathbb{Z}_{\ge 1}$ with $\gcd(a,b)=1$. First, by~\ref{prty-2} 
\begin{equation}
(\Phi_{a+b})^{ab}_*\mu^{a,b}([x], [y])=\mu^{a,b}((\Phi_a^{ab})_*[x], (\Phi^{ab}_b)_*[y] )=\mu^{a,b}([x], [y]).
\end{equation}
We also have $(\Phi_{a+b})^{a+b}_*\mu^{a,b}([x], [y])=\mu^{a,b}([x], [y])$ by~\ref{prty-1}. Since $\gcd(ab, a+b)=1$ it follows immediately that the product $\mu^{a,b}([x], [y])$ is $\Phi_{a+b}$-invariant. Similarly, the product $\mu^{b,a}([y], [x])$ is $\Phi_{a+b}$-invariant. Finally, applying~\ref{prty-3} (together with~\ref{prty-1}) we obtain the desired identity
\begin{equation}
\mu^{a,b}([x], [y])=(-1)^{|y||x|}\mu^{b,a}([y], [x]).
\end{equation}
The proof in the case $\gcd(a,b)>1$ is similar and is omitted.
\end{proof}

\section{Proof of Proposition~\ref{proposition: elementary-properties}}\label{section: proof}
\subsection{Fixed point Floer theory reminder: continuation maps.}

We start by reviewing the basic Floer-theoretic setup, and we refer the reader to \cite{seidelthesis, seidel2015equivariant, shelukhinzhao2021} for a more thorough introduction. To any $M_{\varphi, k}$ we associate the space of periodic almost complex structures on $M$
\begin{equation}
    \mathcal{J}_{\varphi, k}=\{(J_t)_{t \in \mathbb{R}} \mid J_t \text{ is }\omega\text{-compatible}, \, J_t=\varphi^k_*J_{t+k}\},
\end{equation}
where $\varphi^k_*J_{t+k}=d\varphi^{-k} \circ J_{t+k} \circ d\varphi^{k}$. By the standard results of \cite{FHS95} and \cite{DostoglouSalamon} one can achieve transversality for a generic $J \in \mathcal{J}_{\varphi, k}$, and hence one obtains a well-defined cochain complex $(CF^*(\varphi^k), d_{J})$ for any such $J$ by counting sections $u \colon \mathbb{R} \times \mathbb{R}/k\mathbb{Z} \to \mathbb{R} \times M_{\varphi, k}$ of $\pi_k$ satisfying
\begin{equation}\label{eq: floer}
\begin{cases}
    du^{0,1}_J=0;\\
    \lim_{s \to \pm \infty} u(s,t) = x_{\pm},
\end{cases}
\end{equation}
where $x_{\pm} \in \operatorname{Fix}(\varphi^k)$. We note that in such counts we also weigh solutions by their energy to get a well-defined complex over the Novikov ring $\Lambda$. We briefly note that on $\mathbb{R} \times M_{\varphi, k}$ one in fact uses an almost complex structure $j_{\operatorname{std}} \oplus J$ to write down the equation above, and the energy of any such map is measured using the associated $ 2$-form $\Omega= \omega +ds \wedge dt$.
This relies on the Floer--Gromov compactness.  Notice that under the Calabi--Yau assumption one needs an additional ingredient showing that curves with bubbles attached, which can occur and have to be constant in the $\mathbb{R} \times \mathbb{R}/k\mathbb{Z}$ direction, are transversely cut out, and therefore do not occur in the moduli spaces of virtual dimension $\le 1$. This is proved in \cite[Lemma 14.7]{seidelthesis}. We also note that one can carefully treat the maps induced on the orientation lines $o_{x_{\pm}}$, and we refer the reader to \cite[Appendix A]{shelukhinzhao2021} for such a treatment.

Given two almost complex structures $J, J' \in \mathcal{J}_{\varphi, k}$, consider any family $(J_s)_{s \in \mathbb{R}}$ connecting $J$ and $J'$ inside $\mathcal{J}_{\varphi, k}$ (which is a contractible space), i.e.,  $J_s$ satisfies
$$J_s=J \text{ for } s \gg0, \, J_s=J' \text{ for }s \ll 0.$$
Counting solutions to~\eqref{eq: floer} for such $J_s$ defines a continuation map
\begin{equation}
    c(J \to J') \colon CF^*(\varphi^k; J) \to CF^*(\varphi^k; J') .
\end{equation}
It is well known that the continuation map induced on cohomology is an isomorphism and is independent of the particular choice of path $J_s$, see \cite[Theorem 9.6]{seidelthesis}. Moreover, the induced maps on cohomology satisfy
\begin{equation}\label{eq: composition-of-continuations}
c(J' \to J'') \circ c(J \to J')=c(J \to J'').
\end{equation}

To any pair $(\theta, g)$, where $\theta \in [0, k)$ and $g \colon M \to M$ is a symplectomorphism commuting with $\varphi^k$, we get an automorphism $g^\theta=(\theta, g) \colon M_{\varphi, k} \to M_{\varphi, k}.$

To such an automorphism, there is an associated cochain map
\begin{equation}
    g^\theta_{\#} \colon CF^*(\varphi^k; g^\theta_*J) \to CF^*(\varphi^k; J)
\end{equation}
which on a generator $x \in \operatorname{Fix}(\varphi^k)$ acts via $x \mapsto g(x)$, and it takes a solution to~\eqref{eq: floer} for $g^\theta_*J$ to a solution for $ J$:
$$g^{\theta}_{\#}[u](s,t)=g(u(s, t-\theta)).$$
We notice that $(g^\theta)^* \Omega=\Omega$, where we slightly abuse the notation.

Let us note that there is an obvious commutativity relation for the maps induced on cohomology
\begin{equation}\label{eq: action-continuation-commutativity}
    g^{\theta}_{\#} \circ c(J\to g^\theta_*J)=c((g^\theta_*)^{-1}J\to J) \circ g^{\theta}_{\#},
\end{equation}
since given a continuation datum $J_s$ for $c((J\to g^\theta_*J)$, any solution $u$ for it is mapped, under $$u \mapsto g^{\theta}_{\#}[u],$$ to a solution for the continuation datum $(g^\theta_*)^{-1}J_s$ corresponding to the continuation map $c(g^\theta_*)^{-1}J\to J)$. Hence, we have a relation
\begin{equation}
    g^\theta_{\#}\circ c_{(g^\theta_*)^{-1}J_s}=c_{J_s}\circ g^\theta_{\#}
\end{equation}
on the chain level.
We will use the notation
\begin{equation}
    g^\theta_* \colon HF^*(\varphi^k) \to HF^*(\varphi^k)
\end{equation}
to denote the map given by either side of~\eqref{eq: action-continuation-commutativity}. 

We now observe that we have
$$\tau_k^{\theta_0}=\operatorname{Id}^{\theta_0}, \quad \Phi_k=\phi^{\theta=0}, \quad \rho_k=\varphi^{\theta=1}.$$
We notice that $(\tau_k^{\theta_0})_*J_t=J_{t+\theta_0}$. Let us also note that 
$$(g_1^{\theta_1})_* \circ (g_2^{\theta_2})=(g_1\circ g_2)^{\theta_1+\theta_2}_*$$
which follows by combining~\eqref{eq: composition-of-continuations} and~\eqref{eq: action-continuation-commutativity}. 
\begin{lemma}\label{lemma:1}
    The assertion~\ref{prty-1} holds.
\end{lemma}
\begin{proof}
    Consider a generic family $J_{s, \theta}$ of continuation data parametrized by $[0, \theta_0]$ such that 
    \begin{equation}
        \begin{cases}
            J_{s, \theta}=(\tau^{\theta}_k)_*J=J_{t+\theta} \text{ for }s \ll 0 ;\\
            J_{s, \theta}= J \text{ for }s \gg 0.
        \end{cases}
    \end{equation}
    Using this data, we define a map
    $$h \colon CF^*(\varphi^k; J) \to CF^{*-1}(\varphi^k; J)$$
    by counting trajectories in the moduli spaces $\mathcal{M}(x, y; J_{s, \theta})$ for $x, y \in \operatorname{Fix}(\varphi^k)$. We claim that $h$ provides a homotopy between the identity chain map and $(\tau_k^{\theta_0})_*$, and we prove this by analyzing the boundary of  $\mathcal{M}(x, z; J_{s, \theta})$ with $x$ and $z$ of equal grading. The boundary of  $\mathcal{M}(x, z; J_{s, \theta})$ is given by
\begin{gather}
\mathcal{M}(x, z; J_{s, \theta}|_{\theta=0}); \\
\mathcal{M}(x, z; J_{s, \theta}|_{\theta=\theta_0}); \\
\bigsqcup_{y \in \operatorname{Fix}(\varphi^k), \, |y|=|x|+1}\mathcal{M}(x, y; J) \times \mathcal{M}(y,z; J_{s, \theta} );\\
\bigsqcup_{\theta' \in [0, \theta_0], \, |y|=|x|-1} \mathcal{M}(x,y; J_{s, \theta}|_{\theta=\theta'}) \times \mathcal{M}(y, z; J_{t+\theta'}).
\end{gather}

Therefore, we get a chain of identities
\begin{equation}
(\tau_k^{\theta})_{\#}\circ c(J \to J_{t+\theta_0})-\operatorname{Id}=hd_{J_t}+\sum_{\theta' \in [0, \theta_0]} d_{J_{t+\theta'}}((\tau_k^{\theta'})_\# \circ h_{\theta'})=hd_{J_t}+d_{J_t}h,
\end{equation}
where the latter identity follows since there is a natural identification between curves solving~\eqref{eq: floer} for $J_t$ and for any $J_{t+\theta'}$. Here we rely on the fact that $(\tau_k^{\theta})_{\#}$ acts via the identity on the chain level.
\end{proof}

\begin{remark}
    We notice that the proof above is almost identical to the proof of the well-definedness of the BV operator on symplectic cohomology, see \cite[Section 2.1]{abouzaid2015}.
\end{remark}

\subsection{Fixed point Floer theory reminder: pair-of-pants product.}

To describe the maps $$f_{a, b} \colon P_{a, b} \to \mathbb{R} \times \mathbb{R}/\mathbb{Z}$$ we use the following familiar slit-model for presenting the pair of pants; see e. g. \cite[Section 3.2]{abbondandolo2010floer}. Consider the strip $S_{a,b}$ given by $\mathbb{R} \times [-a, b]$ with a slit along the ray $\mathbb{R}_{> 0} \times \{0\}$. The pair of pants $P_{a,b}=S_{a,b}/ \sim$ is further obtained by introducing the identifications
\begin{gather}
(s, -a) \sim (s, 0^{-}), \quad (s, b) \sim (s, 0^{+}) \text{ for }s\ge0; \\
(s, -a) \sim (s, b) \text{ for }s \le 0.
\end{gather}

We equip $P_{a,b}$ with a complex structure which is induced from the embedding of $S_{a,b}$ into $\mathbb{C}$ at every point except the origin. At the origin, the complex structure is given by  the local coordinate
\begin{equation}
\{\zeta \in \mathbb{C} \mid |\zeta| \le 1/2\} \mapsto \begin{cases} [\zeta^2], \, \operatorname{Im} \zeta \ge 0; \\  [\zeta^2+ib], \, \operatorname{Im} \zeta \le 0, \operatorname{Re} \zeta \ge 0 ;\\  [\zeta^2-ia], \, \operatorname{Im} \zeta \le 0, \operatorname{Re} \zeta \le 0. \end{cases}
\end{equation}

In this model, the branched cover $f_{a,b} \colon P_{a,b} \to \mathbb{R} \times \mathbb{R}/\mathbb{Z}$ is given by 
$$[s,t] \mapsto [s,t]$$
which has a unique ramification point at the origin. It is straightforward to check that this presentation of $f_{a,b}$ is equivalent to the one given in the introduction up to biholomorphisms.

Picking an arbitrary $R_0 \gg 0$, we equip $P_{a,b}$ with two positive ends and a negative end
\begin{gather}
\varepsilon_1^+ \colon [0, +\infty) \times \mathbb{R}/a \mathbb{Z} \to P_{a,b}, \quad \quad (s,t) \mapsto (R_0+s, t-a), \quad t \in[0, a);\\
\varepsilon_2^+ \colon [0, +\infty) \times \mathbb{R}/b \mathbb{Z} \to P_{a,b}, \quad \quad (s,t) \mapsto (R_0+s, t), \quad t \in[0, b);\\
\varepsilon^- \colon (-\infty, 0] \times \mathbb{R}/(a+b) \mathbb{Z} \to P_{a,b}, \quad \quad (s,t) \mapsto (-R_0+s, t), \quad t \in[0, a+b).
\end{gather} 
\begin{figure}[h]
    \centering
    \includegraphics[width=1.1\linewidth]{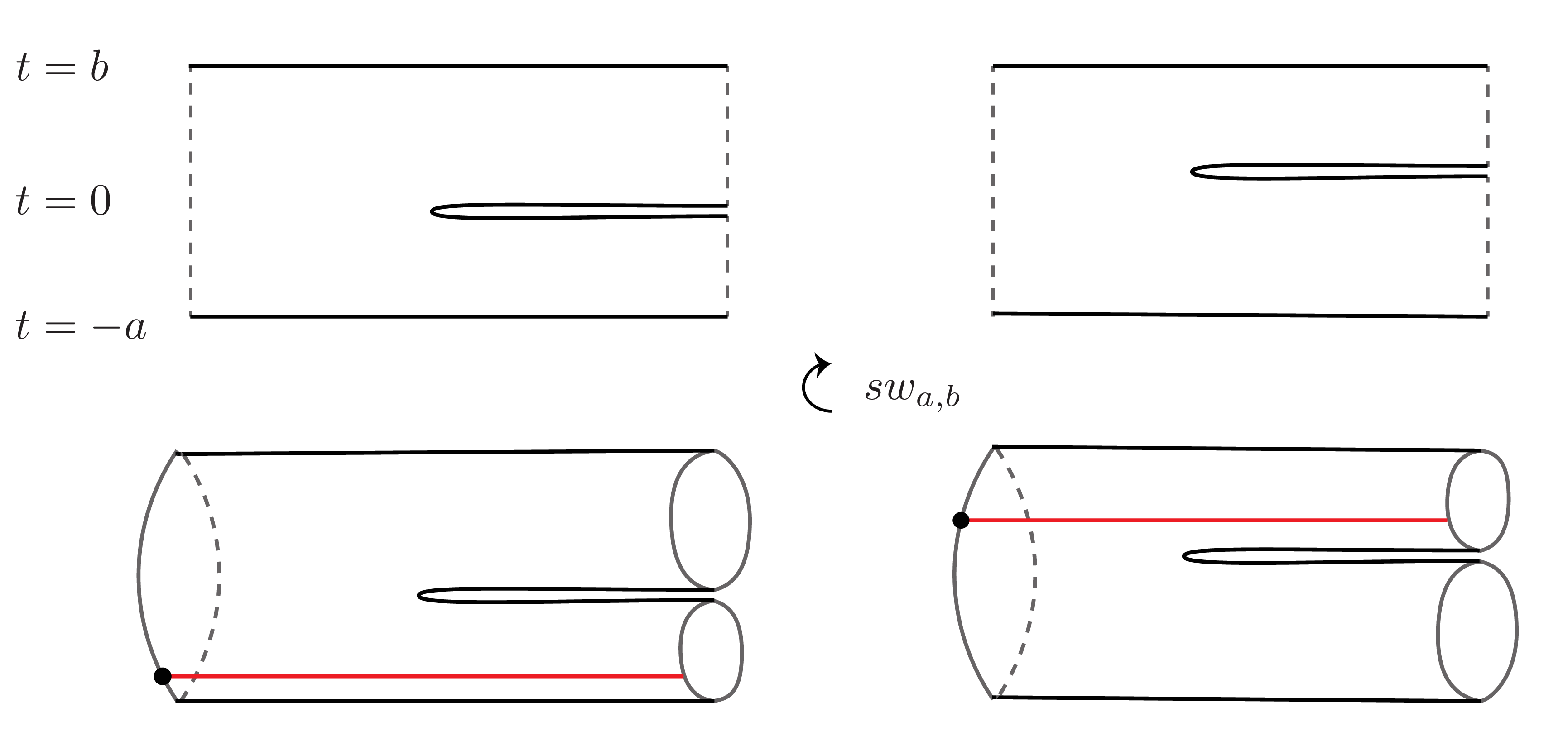}
    \caption{Here we illustrate the slit model for the pair of pants and the action of the swap map $sw_{a,b}$, which takes $P_{a,b}$ on the left into $P_{b,a}$ on the right. The black dot illustrates the marker $t=0$ (shifted slightly upwards for convenience) on the outgoing end and its image under $sw_{a,b}$.}
    \label{fig: slit-swap}
\end{figure}
By pulling back symplectic fiber bundle $\mathbb{R} \times M_{\varphi} \to \mathbb{R} \times \mathbb{R}/\mathbb{Z}$ along $f_{a,b}$ we obtain a symplectic fiber bundle
\begin{equation}
\pi_{a,b} \colon E_{a, b} \to P_{a,b},
\end{equation}
which over the ends is isomorphic to $[0, +\infty)  \times M_{\varphi, a}, \, [0, +\infty) \times M_{\varphi, b}, \, (-\infty, 0] \times M_{\varphi, a+b}$, respectively.
Fix  some almost complex structures $J^a \in \mathcal{J}_a, \, J^b \in \mathcal{J}_b, \, J^{a+b} \in \mathcal{J}_{a+b}$. 
\begin{definition}
We define $\mathcal{D}_{a,b}(J^a, J^b, J^{a+b})$ to be the set of Floer data on $P_{a,b}$ compatible with $(J^a, J^b, J^{a+b})$, where a Floer datum $D=(J, H)$ consists of a domain-dependent almost complex structure $J$ on $P_{a,b}$ which coincides with $J^a, J^b, J^{a+b}$ on the positive and negative ends, respectively, and $H$ is a domain-dependent Hamiltonian function on $M$, which vanishes on the ends. 
\end{definition}

As observed in \cite[Section (4c), p. 40]{seidel2015equivariant} the introduction of additional perturbation data (on top of domain-dependent almost complex structures) is necessary, because otherwise constant solutions are not transversely cut out (this is not the case for the differential and continuation maps). Given any regular Floer datum $D=(J,H) \in \mathcal{D}_{a,b}(J^a, J^b, J^{a+b})$ we define the pair-of-pants product
\begin{equation}
\mu^{a,b} \colon HF^*(\varphi^{a}) \otimes HF^*(\varphi^{b}) \to HF^*(\varphi^{a+b})
\end{equation} 
by counting sections $u \colon P_{a,b} \to E_{a,b}$ satisfying
\begin{equation}\label{eq: Floer-pair-of-pants}
(du-X_H\otimes f_{a,b}^*dt)^{0,1}_J=0.
\end{equation}
with limiting conditions given by $x \in \operatorname{Fix}(\varphi^a), y \in \operatorname{Fix}(\varphi^b)$ at the incoming ends, and $z \in \operatorname{Fix}(\varphi^{a+b})$ at the outgoing end. It is well-known that the pair of pants product is in fact independent of the choice of $D \in \mathcal{D}_{a,b}(J^a, J^b, J^{a+b})$.

\begin{lemma}\label{lemma:2}
  The assertion~\ref{prty-2} holds.
\end{lemma}
\begin{proof}
We have the following automorphism $\Phi_{a,b}$ of the symplectic fiber bundle $\pi_{a,b} \colon E_{a,b} \to P_{a,b}$ which in the slit-model coordinates is simply given by
$$[s, t, x] \mapsto [s, t, \varphi(x)].$$
\begin{figure}[h]
    \centering
    \includegraphics[width=1\linewidth]{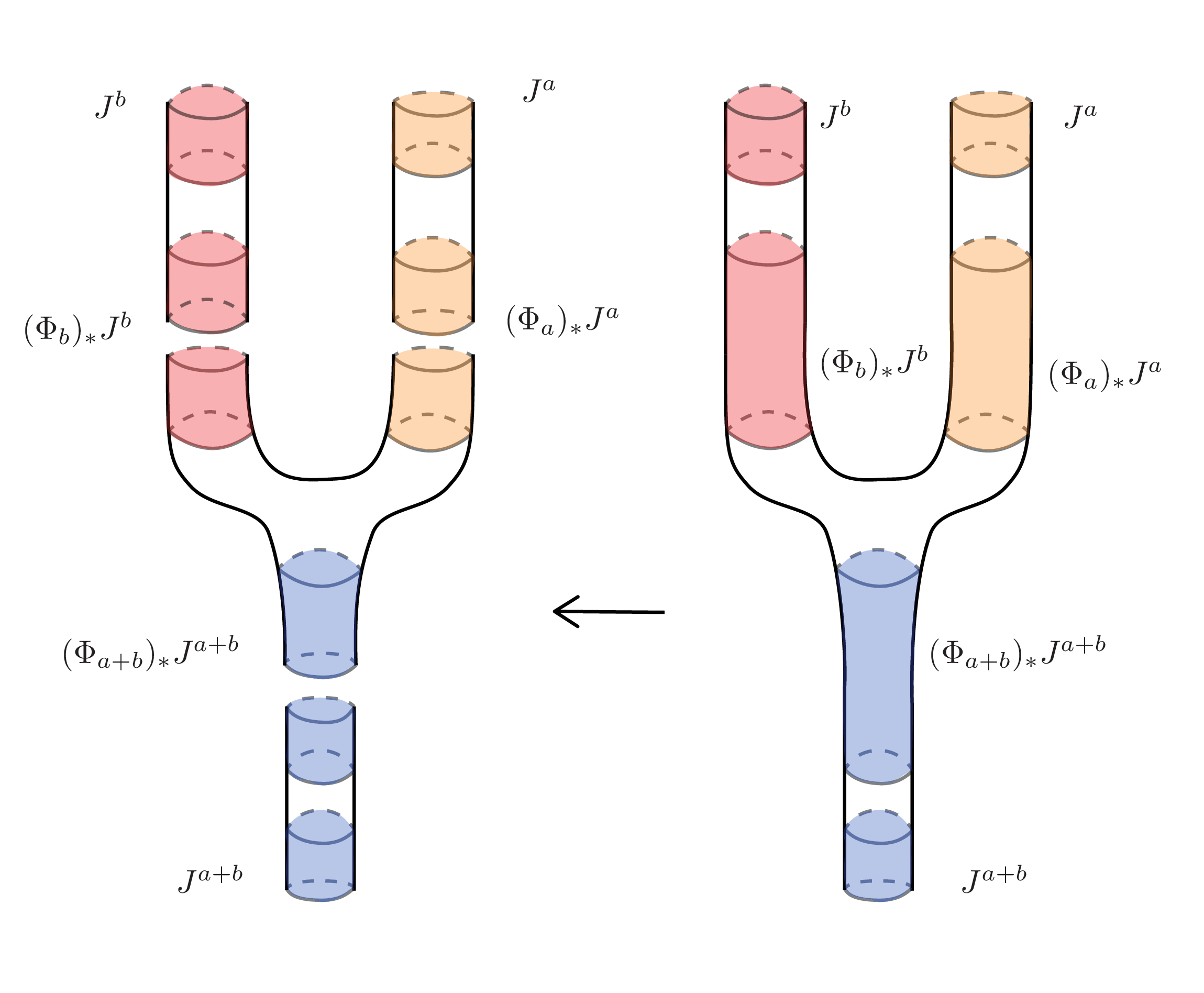}
    \caption{Here we illustrate the homotopy involved in the proof of~\eqref{eq:identity-pants}. The long necks in the middle of the picture on the right are obtained by gluing the corresponding ends in the picture on the left.}
    \label{fig:homotopy-pair-pants}
\end{figure}
Given $D \in \mathcal{D}_{a,b}(J^a, J^b, J^{a+b})$, we have $(\Phi_{a,b}^{-1})_* D \in \mathcal{D}_{a,b}((\Phi_a^{-1})_*J^a, (\Phi_b^{-1})_*J^b, (\Phi_{a+b}^{-1})_*J^{a+b})$. Using a gluing homotopy, similar to the one involved in the proof of~\eqref{eq: composition-of-continuations}, we get the following identity
\begin{gather}\label{eq:identity-pants}
\mu^{a,b}_{(\Phi_{a,b}^{-1})_*D}((\Phi_a)_{\#}[x],(\Phi_b)_{\#}[y] )  \\
=c(J^{a+b} \to (\Phi_{a+b}^{-1})_*J^{a+b}) \circ \mu^{a,b}(c((\Phi_a^{-1})_*J^a \to J^a)(\Phi_a)_{\#}[x], c((\Phi_b^{-1})_*J^b \to J^b)(\Phi_b)_{\#}[y]), \nonumber
\end{gather}
and we illustrate this homotopy in Figure~\ref{fig:homotopy-pair-pants}. Multiplying on the left by $c((\Phi_{a+b}^{-1})_*J^{a+b} \to J^{a+b}  )$ we get 
\begin{equation*}
\mu^{a,b}((\Phi_a)_*[x], (\Phi_b)_*[y])=c((\Phi_{a+b}^{-1})_*J^{a+b} \to J^{a+b}  )\circ \mu^{a,b}_{(\Phi_{a,b}^{-1})_*D}((\Phi_a)_{\#}[x],(\Phi_b)_{\#}[y] )  =(\Phi_{a+b})_* \mu^{a,b}([x], [y]),
\end{equation*}
where the latter identity follows since there is a bijection between solutions of~\eqref{eq: Floer-pair-of-pants} for $D$ and $(\Phi_{a,b})_*D$.
\end{proof}

\begin{lemma}\label{lemma:3}
  The assertion~\ref{prty-3} holds.
\end{lemma}
\begin{proof}

To prove this assertion, we consider the isomorphism of symplectic fiber bundles
\begin{equation}
sw_{a,b} \colon E_{a,b} \to E_{b,a}
\end{equation}
given by swapping the inputs; see Figure~\ref{fig: slit-swap} (we notice that the map $sw_{1,1}$ is a well-known involution on the pair of pants $P_{1,1}$, see e. g. \cite[Section (2c)]{seidel2015equivariant}). In the split model coordinates, it is given by
$$[s,t,x] \mapsto [s, t+a, x].$$
Clearly, for $D \in \mathcal{D}_{a,b}(J^a, J^b, J^{a+b})$ we have $(sw_{a,b}^{-1})_*D \in \mathcal{D}_{b,a}(J^b, J^a, (\rho_{a+b}^a)^{-1}_*J^{a+b})$. The reason for this is that this action swaps the incoming ends, and on the outgoing end $(-\infty, 0] \times M_{\varphi, a+b}$ it acts via $\rho^{a}_{a+b}$ on the second coordinate (notice that we use the fiber product coordinates).
For any $x \in \operatorname{Fix}(\varphi^a), \, y \in \operatorname{Fix}(\varphi^b)$ this gives
\begin{equation}
\mu^{b,a}_{(sw_{a,b}^{-1})_*D}([y], [x])=(-1)^{|y||x|}(\rho_{a+b}^a)_{\#}\mu_{D}([x],[y]),
\end{equation} 
and composing both sides with the continuation map $c((\rho_{a+b}^a)_*J^{a+b} \to J^{a+b})$ we get the desired statement. Notice that the sign difference comes solely from the Koszul sign corresponding to changing the order of orientation lines $o_x$ and $o_y$, which is involved in defining the canonical maps on orientation lines using the determinant of the linearized operator for each curve.
\end{proof}

\section{Seidel representation as an obstruction to commutativity}\label{section: seidel-representation-commutativity}
Here we precisely measure the failure of commutativity of the pair-of-pants product on Floer cohomology for two Hamiltonian diffeomorphisms. 

\subsection{Recollections on Floer cohomology and Seidel representation.}
In this section we will work with Floer cohomology defined over the extended Novikov ring $\Lambda[q, q^{-1}]$ with a variable $q$ of degree $|q|=2$. We proceed by reviewing the classical Floer cohomology package, including PSS and SSP maps, which were introduced in \cite{PSS}. We follow closely the treatment given in \cite[Chapter 12]{mcduffsalamon2004}.

To any smooth nondegenerate Hamiltonian function $H \in C^\infty(M)$, we associate a cochain complex
\begin{equation}
    CF^*(H)
\end{equation}
given by \emph{equivariant} linear functionals $\ell \colon \widetilde{P}(H) \to \Lambda[q,q^{-1}]$, where $\widetilde{P}(H)$ is the set of \emph{capped} Hamiltonian orbits, i.e., classes of equivalence of pairs $[x,v]$, where $x(t)$ is a time-$1$ Hamiltonian orbit of $H$, and $v \colon D^2 \to M$ is a \emph{capping disk} satisfying $v(e^{2\pi i t})=x(t)$, with 
\begin{equation}
    (x,v) \sim (x, v') \iff \omega(v \#\overline{v'})=0.
\end{equation}
The equivariance is assumed under the action of $\pi_2(M)$ given by \emph{recappings}, i.e., it is required that any such $\ell$ satisfies
\begin{equation}
    \ell([x,v\#A])=\ell([x,v])T^{\omega(A)}q^{c_1(A)}.
\end{equation}
The grading on $CF^*(H)$ is defined via the Conley-Zehnder index of a given Hamiltonian orbit computed using the capping disk for each pair $[x,v] \in \widetilde{P}(H)$. We also note that each element $[x,v]\in \widetilde{P}(H)$ is equipped with action given by the formula
\begin{equation}
    \mathcal{A}_H([x,v])=-\int_{D^2} v^*\omega-\int_0^1H_   t(x(t))dt,
\end{equation}
and we have 
\begin{equation}\label{eq: action-recapping}
    \mathcal{A}_H([x, v\#A])=\mathcal{A}_H([x,v])-\omega(A), \text{ for any }A\in \pi_2(M).
\end{equation}
Finally, the differential is given by counting cylinders in the dimension $1$ moduli spaces between two orbits $x$ and $y$, and the moduli space $\mathcal{M}([x, v], [y,v'])$ (which requires an additional choice of almost complex structure) consists of those solutions to the Floer equation $$u \colon \mathbb{R} \times S^1 \to M$$ for which $v \# u=v'$.

For each pair of Hamiltonians $H_1$ and $H_2$ there is a continuation map, inducing an isomorphism on the cohomology level:
$c_{H_1 \to H_2} \colon CF^*(H_1) \to CF^*(H_2)$
which on the chain level is given by counting cylinders with Floer data interpolating between $H_1$ and $H_2$ as before.

As in the case of fixed point Floer cohomology, there is a pair- of-pants product
\begin{equation}
    \mu_{H_1, H_2} \colon HF^*(H_1) \otimes HF^*(H_2) \to HF^*(H_1 \#H_2),
\end{equation}
where \begin{equation}
    H_1 \#H_2(t,x)=H_1(t,x)+H_2(t, \varphi_{H_1}^{-t}(x)).
\end{equation}
It is given by solutions of the Floer equation on the pair-of-pants with Floer data at the incoming ends dictated by $H_1$ and $H_2$, and on the outgoing end by $H_1\#H_2$.

\smallskip
On top of this, there are PSS and SSP maps relating the Hamiltonian Floer cochain complex and the Morse complex of a smooth Morse function $f$
\begin{gather}
    \Psi^{PSS}_H \colon CF^*(H) \to CM(f, \Lambda[q, q^{-1}]) \\
    \Psi^{SSP}_H \colon CM(f, \Lambda[q,q^{-1}]) \to CF^*(H)
\end{gather}
which at the cohomology level induce isomorphisms between Floer cohomology $HF^*(H)$ and quantum cohomology $QH(M; \Lambda[q,q^{-1}])$, and are inverses of each other.

\begin{figure}[h]
    \centering
    \includegraphics[width=0.8\linewidth]{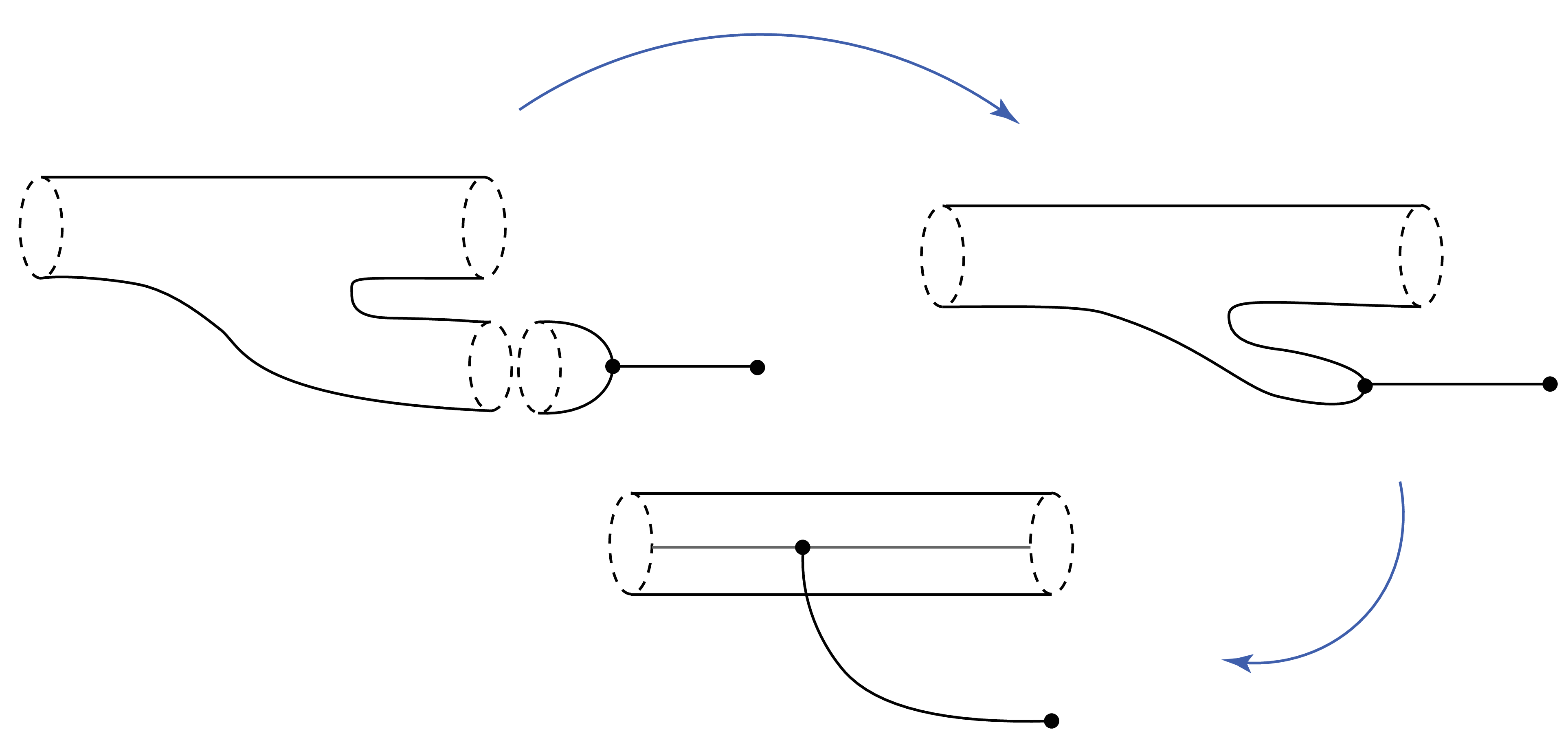}
    \caption{We illustrate the gluing argument showing the identification between the two $QH^*(M)$-module structures on $HF^*(H)$. The arrows show in which order the configurations appear in the $1$-parameter moduli space.}
    \label{fig: pss-moduli}
\end{figure}

In \cite{PSS} it is shown that these maps satisfy several structural properties. In particular, the $PSS$ and $SSP$ maps commute with continuation maps, i.e., on the cohomology level 
\begin{equation}\label{eq: continuation-pss}
    \Psi^{PSS}_{H_1}=\Psi^{PSS}_{H_2} \circ c_{H_1 \to H_2}, \quad c_{H_1\to H_2}\circ\Psi^{SSP}_{H_1}=\Psi^{SSP}_{H_2}
\end{equation}
for any two nondegenerate Hamiltonian functions $H_1$ and $H_2$. The SSP maps also respect the product structures, i.e.,  
\begin{gather}\label{eq: pss-ring-hom}
    \Psi^{SSP}_{H_1 \#H_2}(a*b)=\mu_{H_1,H_2}(\Psi_{H_1}^{SSP}(a), \Psi^{SSP}_{H_2}(b)) \\ \text{ for any }a,b \in QH(M; \Lambda[q, q^{-1}]). \nonumber
\end{gather}
It also allows us to introduce a module structure over quantum cohomology
\begin{gather}\label{eq: module-over-qh}
    QH^*(M; \Lambda[q, q^{-1}]) \otimes HF^*(H) \to HF^*(H) \\
    \alpha \otimes a \mapsto \mu_{H,H}^H(\Psi^{SSP}(\alpha), a) \nonumber,
\end{gather}
where by $\mu^H_{H,H}$ we mean the pair of pants product with outgoing Floer data also given by $X_Hdt$.
Alternatively, the same module structure can be defined by counting cylinders with a constraint at $z_0=(0,0) \in \mathbb{R} \times \mathbb{R}/\mathbb{Z}$ for passing through a point on a given cycle (represented by an unstable manifold). Applying Lalonde's composition theorem \cite[Theorem 2.10]{Lalonde2004}, one immediately sees that both of these module structures are equivalent, which we illustrate in Figure~\ref{fig: pss-moduli}.

\bigskip
Finally, we recall that to any given class in $\pi_1(\operatorname{Ham}(M))$ of a loop $\gamma$ there are associated actions on both Floer cohomology and quantum cohomology. To any such loop $\gamma$ one associates a symplectic fiber bundle $E_\gamma \to S^2$ over a sphere with fibers isomorphic to $M$, using $\gamma$ as a \emph{clutching map} : 
\begin{equation}\label{eq: clutching}
    E_\gamma=\mathbb{C}_+ \times M \cup \mathbb{C}_- \times M /\sim , \quad (e^{2\pi(s+it)}, \gamma_t(m)) \sim (e^{-2\pi(s+it)}, m).
\end{equation}

\begin{definition}
The \emph{Seidel element} $\mathcal{S}(\gamma) \in QH^{\times}(M; \Lambda[q, q^{-1}])$ is defined by the formula
\begin{equation}
    \mathcal{S}(\gamma)= \sum_{A \in H_2^{\operatorname{sec}}(E_\gamma)}\mathcal{S}_{A}(\gamma)q^{c_\gamma(A)}T^{\omega_\gamma(A)},
\end{equation}
where $H_2^{\operatorname{sec}}(E_\gamma)$ is the set of homology classes that can be represented by sections, $c_\gamma\in H^2(E_\gamma)$ is the vertical Chern class of $E_\gamma \to S^2$, $\omega_\gamma \in H^2(E_\gamma)$ is the \emph{coupling class} of $E_\gamma \to S^2$ (which can be represented as a $2$-form restricting to $\omega$ on each fiber), and $\mathcal{S}_A(\gamma)$ is the cohomology class Poincar\'{e} dual to the pseudocycle defined by evaluation map at $0 \in D^2_+$ applied to the moduli space $\mathcal{M}(A)$ of pseudoholomorphic sections of $E_\gamma \to S^2$ in the class $A$.
\end{definition}
One can also treat $\mathcal{S}(\gamma)$ as an element of the automorphism group of $QH^*(M; \Lambda[q,q^{-1}])$ acting via quantum multiplication $a \mapsto S(\gamma)*a$.
\begin{remark}
    Working over $\Lambda[q,q^{-1}]$ allows one to remove dependency on a choice of a reference section as in the original construction in \cite{seidelpi1}.
\end{remark}

To introduce the action of a loop $\gamma$ on Hamiltonian Floer cohomology, we first pick a reference section of $E_\gamma \to S^2$, which we treat as a map 
\begin{equation}
    \tau \colon D^2_- \to M
\end{equation}
satisfying $\tau(e^{-2\pi i t})=\gamma_t^{-1}(x_0)$, where $x_0 \in M$ is a fixed point. Using the clutching presentation~\eqref{eq: clutching}, any such map extends to a section with $\mathbb{C_+}$ mapping to $x_0$.

Let $K_t$ be a generating (time-dependent) Hamiltonian for the loop $\gamma$. A pair $(\gamma, \tau)$ provides a map 
\begin{equation}
    (\gamma, \tau)^*\colon \widetilde{\mathcal{P}}(H) \to \widetilde{\mathcal{P}}(\gamma^*H),
\end{equation}
where $(\gamma^*H)_t=(H_t-K_t)\circ \gamma_t, \, t\in \mathbb{R}/\mathbb{Z}$. It
acts on an element $[x, v] \in \widetilde{\mathcal{P}}(H)$, where $v$ maps all points $z$ with $|z|\le 1/2$ to a fixed point, via
\begin{gather}
    x(t) \mapsto \gamma^*x(t) \coloneqq \gamma_t^{-1}(x(t));\\
    v\mapsto (\gamma, \tau)^*v \coloneqq \begin{cases}
        \gamma_t^{-1}(v(re^{2\pi i t})), \quad \text{for } 1/2 \le r \le 1 ,\\
        \tau(2re^{-2\pi it}), \text{ for }0 \le r \le 1/2 .
    \end{cases}
\end{gather}
Crucially, this map satisfies the following properties
\begin{gather}
    (\gamma, \tau)^*[x, v \#A]=(\gamma, \tau\#(-A))^*[x,v]; \label{eq: properties-for-seidel-action1}\\
    CZ((\gamma, \tau)^*[x,v])=CZ([x,v])-2c_\gamma(\tau); \label{eq: properties-for-seidel-action2}\\
    \mathcal{A}_{\gamma^*H}((\gamma, \tau)^*[x,v])=\mathcal{A}_H([x,v])+\omega_\gamma(\tau). \label{eq: properties-for-seidel-action3}
\end{gather}
    We then get an induced map 
    \begin{equation}
        \mathcal{R}_H(\gamma, \tau) \colon HF^*(H, J) \to HF^*(\gamma^*H, \gamma^*J)
    \end{equation}
which on the chain level is given by
\begin{equation}
    (\mathcal{R}_H(\gamma, \tau)\ell)\big((\gamma, \tau)^*[x,v]\big)=\ell([x,v])q^{-c_\gamma(\tau)}T^{-\omega_\gamma(\tau)}.
\end{equation}
This map is clearly an isomorphism, as there is a bijection between solutions to Floer equations provided by pulling back the Floer data along $\gamma$. We also note that using~\eqref{eq: properties-for-seidel-action1} and~\eqref {eq: properties-for-seidel-action2} one shows that this map is degree-preserving and is independent of the choice of section $\tau$. We drop it from the notation from now on.

\begin{definition}
    The \emph{Seidel representation} on Floer cohomology
    \begin{equation}
        \mathcal{S}_H(\gamma) \colon HF^*(H) \to HF^*(H),\\
    \end{equation}
    is given by
    \begin{equation}\label{eq: seidel-representation-on-hf}
         \mathcal{S}_H(\gamma)=c_{(\gamma^*H, \gamma^*J)\to(H,J)} \circ\mathcal{R}_H(\gamma) .
    \end{equation}
\end{definition}

\begin{theorem}[Seidel]\label{theorem: Seidel-Hamiltonian}
    The SSP map $\Psi^{SSP}_H \colon QH^*(M; \Lambda[q, q^{-1}]) \to HF^*(H)$ is an isomorphism of $\pi_1(\operatorname{Ham}(M))$-representations, i.e.,
    \begin{equation}
        \Psi^{SSP}_H(\mathcal{S(\gamma)* \cdot})=\mathcal{S}_H(\gamma)(\Psi^{SSP}_H(\cdot)),
    \end{equation}
    implied by
    \begin{equation}
        \mu_{H,H}(\Psi^{SSP}_H(\mathcal{S}(\gamma)), \cdot)=\mathcal{S}_H(\gamma)(\cdot).
    \end{equation}
\end{theorem}

\begin{figure}[h]
    \centering
    \includegraphics[width=0.7\linewidth]{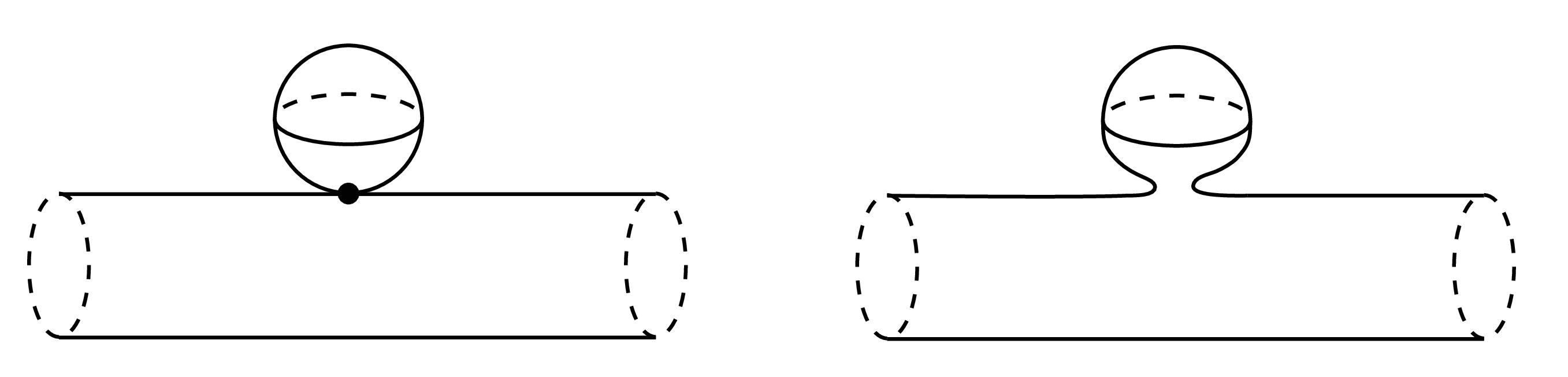}
    \caption{Identification between Seidel element actions on $HF^*(\varphi)$.}
    \label{fig: gluing-for-fixed-points}
\end{figure}

\begin{remark}\label{remark: reduction-from-Floer-to-fixed}
We note that one can reduce the Seidel representation from Hamiltonian Floer cohomology $HF^*(H)$ to the fixed point Floer cohomology $HF^*(\varphi_H)$ as follows.

As before, the chain complex for $CF^*(\varphi_H)$ is the $\mathbb{Z}/2N\mathbb{Z}$-graded module generated over $\Lambda$ by fixed points of $\varphi_H$, which are in $1$-to-$1$ correspondence with the set $\mathcal{P}(H)$ of time-$1$ orbits of $X_H$.

At the cochain level 
\begin{equation}
    \operatorname{red}_H \colon CF^*(H) \to CF^*(\varphi_H)
\end{equation} is induced by setting $q=1$, and sending the dual $\delta_{[x,v]}$ of $[x,v]$ to $\delta_xT^{\mathcal{A}_H([x,v])}$, which gives a well-defined map by~\eqref{eq: action-recapping}. There is a clear identification between Floer-theoretic counts for the differential for both $CF^*(\varphi_H)$ and $CF^*(H)$. We notice that the reduction of the map $\mathcal{R}_H(\gamma)$ is simply the identity, as the fixed points of $\varphi_H$ and $\varphi_{\gamma^*H}$ are the same, and the Seidel representation is simply given by the continuation map
\begin{equation}
    \mathcal{S}_H(\gamma)=c_{\gamma^*J \to J} \colon CF^*(\varphi_H) \to CF^*(\varphi_H).
\end{equation}
Seidel in \cite[Section 10]{seidelthesis} introduced a module structure
\begin{equation}
    *\colon QH^*(M; \Lambda) \otimes HF^*(\varphi_H) \to HF^*(\varphi_H) 
\end{equation}
given by counting those sections of $M_{\varphi_H}$ which at a point $(0,0) \in \mathbb{R} \times \mathbb{R}/\mathbb{Z}$ pass through a given cycle, e.g.,  represented by an unstable manifold of a critical point.

The upgrade of Seidel's Theorem~\ref{theorem: Seidel-Hamiltonian} to fixed point Floer cohomology then states the following identity
\begin{equation}\label{eq: seidel-theorem-for-fixed-points}
    \mathcal{S}(\gamma)* \cdot=\mathcal{S}_H(\gamma)(\cdot).
\end{equation}
We will not need this statement in this form; however, it is of significant interest since it applies to fixed point Floer cohomology of any symplectomorphism. The proof is a \emph{gluing argument} akin to the one given in \cite[Section 8]{seidelpi1}, and we provide a cartoon of the suggested proof strategy in Figure~\ref{fig: gluing-for-fixed-points}.
\end{remark}

\subsection{Measuring commutativity.}

Let $\varphi_H$ and $\varphi_G$ be Hamiltonian diffeomorphisms associated with two smooth functions $H,G \in C^\infty(M)$ (since we assume that $H$ and $G$ are non-degenerate, we also consider time-dependent Hamiltonians here) such that
\begin{equation}
    \varphi_H \circ \varphi_G=\varphi_G \circ \varphi_H.
\end{equation}
At the level of fixed point Floer cohomology, it makes sense to ask whether the pair-of-pants product 
\begin{equation}
    \mu_{\varphi_H, \varphi_G} \colon HF^*(\varphi_H) \otimes HF^*(\varphi_G) \to HF^*(\varphi_H\varphi_G)
\end{equation}
coincides with the pair-of-pants product $\mu_{\varphi_G, \varphi_H}$ precomposed with the map swapping the inputs.

To lift this question to the level of Floer cohomology, we first need to lift the identification 
\begin{equation}
    HF^*(\varphi_H\circ\varphi_G)\cong HF^*(\varphi_G\circ \varphi_H).
\end{equation}

A natural way to do so comes from considering the \emph{commutator loop}
\begin{equation}
    \gamma_t\coloneqq [\varphi_H^t, \varphi_G^t]=\varphi_H^t\varphi_G^t\varphi_H^{-t}\varphi_G^{-t}.
\end{equation}
Let us note that
\begin{equation}
    \gamma^*(H\#G)=G\#H.
\end{equation}
Therefore, the map 
\begin{equation}
    \mathcal{R}(\gamma) \colon HF^*(H\#G) \to HF(G\#H)
\end{equation}
serves as the natural lift of the identity map in the fixed point Floer cohomology by the discussion in Remark~\ref{remark: reduction-from-Floer-to-fixed}.

\begin{theorem}\label{theorem: measuring commutativity of pair-of-pants}
    The following identity holds
    \begin{equation}\label{eq: commutativity-relation-hf}
        \mathcal{R}(\gamma)\big[\mu_{H,G}(a, b)\big]=(-1)^{|a||b|}\mathcal{S}_{G\#H}(\gamma)\big[\mu_{G,H}(b,a)\big]
    \end{equation}
     for any homogeneous $a \in HF^*(H), b \in HF^*(G)$. 

     After reducing this identity to fixed point Floer cohomology, one also obtains
     \begin{equation}\label{eq: commutativity-relation-fixed-point}
         \mu_{\varphi_H, \varphi_G}(\tilde{a},\tilde{b})=(-1)^{|a||b|}\mathcal{S}(\gamma)*\mu_{\varphi_G, \varphi_H}(\tilde{b},\tilde{a})
     \end{equation}
     for any $\tilde{a} \in HF^*(\varphi_H),  \tilde{b} \in HF^*(\varphi_G)$.
\end{theorem}

\begin{proof}
    Let $\alpha \in QH(M; \Lambda[q, q^{-1}])$. We first show that
    \begin{equation}\label{eq: seidel-theorem-paraphrased}
    \mathcal{R}(\gamma) \circ \Psi^{SSP}_{H\#G}(\alpha)=\Psi^{SSP}_{G\#H}(\mathcal{S}(\gamma)*\alpha) . 
    \end{equation}
    First, by Theorem~\ref{theorem: Seidel-Hamiltonian} we have
    \begin{equation}
        \mathcal{S}_{H\#G}(\gamma)(\Psi_{H\#G}^{SSP}(\alpha))=\Psi^{SSP}_{H\#G}(\mathcal{S}(\gamma)*\alpha).
    \end{equation}
    Applying $\Psi^{PSS}_{H\#G}$ to both sides, and using~\eqref{eq: continuation-pss} and~\eqref{eq: seidel-representation-on-hf} we obtain
    \begin{equation}
        (\Psi^{PSS}_{G\#H} \circ \mathcal{R}(\gamma) \circ \Psi^{SSP}_{H\#G} )[\alpha]=(\Psi^{PSS}_{H\#G}\circ c_{G\#H \to H\#G}\circ \mathcal{R}(\gamma) \circ \Psi^{SSP}_{H\#G})[\alpha]=\mathcal{S}(\gamma)*\alpha.
    \end{equation}
    Applying $\Psi^{SSP}_{G\#H}$ to both sides we obtain the identity~\eqref{eq: seidel-theorem-paraphrased}.
    
    Now to prove the Theorem, we first pick $\alpha, \beta \in QH^*(M; \Lambda[q,q^{-1}])$ such that $a=\Psi^{SSP}_H(\alpha), \, b=\Psi^{SSP}_G(\beta).$ First, by~\eqref{eq: pss-ring-hom} we have 
    \begin{equation}\label{eq: proof-of-thm-1}
        \mathcal{R}(\gamma)[\mu_{H,G}(a,b)]=\mathcal{R}(\gamma)\circ \Psi^{SSP}_{H\#G}(\alpha*\beta).
    \end{equation}
    Applying~\eqref{eq: seidel-theorem-paraphrased} and graded commutativity of quantum cohomology, we get
    \begin{equation}\label{eq: proof-of-thm-2}
        \mathcal{R}(\gamma)\circ \Psi^{SSP}_{H\#G}(\alpha*\beta)=(-1)^{|a||b|}\Psi_{G\#H}^{SSP}(\mathcal{S}(\gamma)*\beta*\alpha).
    \end{equation}
    Finally, applying Theorem~\ref{theorem: Seidel-Hamiltonian} and~\eqref{eq: pss-ring-hom} we get
    \begin{equation}\label{eq: proof-of-thm-3}
        (-1)^{|a||b|}\Psi_{G\#H}^{SSP}(\mathcal{S}(\gamma)*\beta*\alpha)=(-1)^{|a||b|}\mathcal{S}_{G\#H}(\gamma)[\mu_{G,H}(b,a)].
    \end{equation}
    Combining~\eqref{eq: proof-of-thm-1},~\eqref{eq: proof-of-thm-2} and~\eqref{eq: proof-of-thm-3} we obtain the first statement of the Theorem. The second statement follows since the module structures over quantum cohomology are given by counting identical curves for both fixed point Floer cohomology and Hamiltonian Floer cohomology; see the discussion following~\eqref{eq: module-over-qh}. 
\end{proof}

\begin{remark}
    One can give a more direct proof of~\eqref{eq: commutativity-relation-fixed-point} by first observing that the failure of commutativity is measured by the appropriate continuation map, and then applying~\eqref{eq: seidel-theorem-for-fixed-points}.
\end{remark}

\subsection{Examples of commuting pairs.}
\begin{example}[Half-rotations on $S^2$.]
    Consider $\pi$-rotations around $x$- and $y$-axes $R_x^\pi$ and $R_y^{\pi}$ acting on $(S^2, \omega_{S^2})$ with area $1=\omega_S([S^2])$, whose generating Hamiltonians are $H_x=\tfrac{1}{4}x$ and $H_y=\tfrac{1}{4}y$. We then have 
    \begin{equation}
        R_x^{\pi}R_y^{\pi}=R_y^\pi R_x^\pi=R_z^\pi.
    \end{equation}
    The path $\varphi_{H_x}^t\varphi_{H_y}^t$ is homotopic to $\varphi_{H_z}^t$ (rel. endpoints), whereas $\varphi_{H_y}^t\varphi_{H_x}^t$ to $\varphi_{H_z}^{-t}$, showing that the commutator loop $\gamma=[\varphi_{H_x}^t, \varphi_{H_y}^t]$  provides the generator of $\pi_1(SO(3))$ which is famously noncontractible in $\operatorname{Ham}(S^2)$. For instance, applying \cite[Theorem 1.9]{mcdufftolman} (see also \cite[Example 2.6]{mcdufftolman}) one sees that
    \begin{equation}
        \mathcal{S}(\gamma)=xq^{-1}T^{-1/2},
    \end{equation}
    where $x \in H^2(S^2)$ is the Poincar\'{e} dual class of a point, and we use the presentation
    \begin{equation}
        QH^*(S^2)=\Lambda[q,q^{-1}][x]/(x^2-q^2T).
    \end{equation}
    This already shows that both in Hamiltonian Floer cohomology and in fixed point Floer cohomology the commutativity fails for the pair $(H_x, H_y)$.
\end{example}

\begin{example}[Type $A$ generalization]
    Since $PSU(2)\cong SO(3)$ we may treat half-rotations as \emph{clock} and \emph{shift} operators
    \begin{equation}
        C=\operatorname{diag}(1, -1), \quad S=\begin{pmatrix}
            0 & 1\\ 1 & 0
        \end{pmatrix}
    \end{equation}
    which \emph{almost commute} in $SU(2)$, and therefore commute in $PSU(2)$.  The induced actions on $\mathbb{P}^1\cong S^2$ clearly correspond to half-rotations after an appropriate choice of coordinates.

   In arbitrary dimension, clock and shift operators are given by
   \begin{equation}
       C=\operatorname{diag}(1, \zeta_N, \dots, \zeta_N^{N-1}) \text{ where }\zeta_N=e^{2\pi i/N},
   \end{equation}
   and the operator $S$ which cyclically permutes the basis vectors, i.e.,  $S(e_i) = e_{i+1} \operatorname{mod} N$ . These operators almost commute, since 
   \begin{equation}
       CS=\zeta_NSC
   \end{equation}
   and hence their classes in $PU(N)$ commute. To determine the class of the commutator loop in 
   \begin{equation}
       \pi_1(PU(N)) \cong Z(SU(N)) \cong\mu_N,
   \end{equation}
   where the latter is generated by $\zeta_N\cdot \operatorname{Id}$, and $SU(N)$ is the universal cover of $PU(N)$, we observe that we have $[C,S]=\zeta_N\cdot \operatorname{Id} \in SU(N)$, and we treat at is the endpoint of the lift of the commutator loop to the universal cover. Hence, the commutator loop $\gamma$ is the generator of $\pi_1(PU(N))$.

   For the Hamiltonian action of $PU(N)$ on any Grassmanian manifold $Gr(k,N)$ the computation of the Seidel representation goes back to Seidel's original work \cite[Section 11]{seidelpi1}, and in our convention is given by
   \begin{equation}
       \mathcal{S}(\gamma)=PD([Gr(k, N-1)]) \otimes q^{-k}T^{-k/N},
   \end{equation}
   with normalization such that $\omega$ evaluates to $1$ on the class of a line.
   Therefore, in this case the pair-of-pants product does not commute.
\end{example}

\begin{example}[Type $B$ generalization]
    One can also upgrade the half-rotations to the pair of matrices
    \begin{equation}
        A=\operatorname{diag}(-1, -1, 1, \dots, 1), \, B=\operatorname{diag}(1, -1, -1, 1, \dots) \in SO(2N+1),
    \end{equation}
    whose commutator is the full rotation in the plane spanned by the first two vectors. This loop is the generator of
    \begin{equation}
        \pi_1(PSO(2N+1))\cong \mathbb{Z}/2\mathbb{Z}.
    \end{equation}
    The computation of \cite{CMP2009} shows that the Seidel representation is nontrivial on this loop, e.g., for any isotropic Grassmannian $OG(n-k, 2n+1)$ and essentially for any type $B$ flag variety. In the case of $M=OG(n-k, 2n+1)$ one can apply the result of \cite{mcdufftolman} again to conclude that 
    \begin{equation}
        \mathcal{S}(\gamma)=\operatorname{PD}[OG(n-k-1, 2n-1)] \otimes q^{-(n+k)}T^{-1},
    \end{equation}
    where $F \cong OG(n-k-1, 2n-1)$ is a submanifold of those isotropic $(n-k)$-subspaces $V$ which contain the isotropic vector $u_+ \in \operatorname{span}(e_1, e_2)$ of type $(1,0)$ with respect to the standard orientation on it. 

    To see this, we first observe that the commutator loop $\gamma_t$ corresponds to the full rotation in the plane $\operatorname{span}(e_1, e_2)$, whose moment map is given by
    \begin{equation}
        K(V)=|P_Vu_+|^2-|P_Vu_-|^2,
    \end{equation}
    where $u_- \in \operatorname{span}(e_1, e_2)$ is the type $(0,1)$-vector. Clearly, $F$ is the component on which $K$ attains its maximal value, and the action of this circle is in fact semifree. Via a direct computation, we see that $(-1)$-weight components for the induced action on $TM|_F$ appear $-m_{\operatorname{max}}=(n+k)$ many times, and $\operatorname{codim}_{\C}F=n+k$. Since $H_2(M; \Z)$ is generated by the class $L$ of a line we have by \cite[Theorem 1.9]{mcdufftolman}
    \begin{equation}
        \mathcal{S}(\gamma)=\operatorname{PD}[OG(n-k-1, 2n-1)] \otimes q^{-(n+k)}T^{-1}+\sum_{d \ge 1}\alpha_{dL}\otimes q^{-(n+k)+d(n+k)}T^{d-1},
    \end{equation}
    since $c_1(L)=n+k$ and $\operatorname{deg}(\alpha_{dL})=\operatorname{codim}_{\R}F-2c_1(dL)=2(n+k)(1-d)$. Hence $\alpha_{dL}\neq 0$ potentially only in the case $d=1$, and then it is given by $\alpha_L=C\cdot 1_M$.
    
    Finally, in order to show that $C=0$ we apply \cite[Lemma 3.10]{mcdufftolman}, which states that $\alpha_L$ is not zero only if there are stable $J$-holomorphic maps in class of a line which intersect $F$ and pass through an invariant pseudocycle representing a point, which we represent by a point $x \in F_{\operatorname{min}}=\{V \mid u_- \in V\}$. Any stable map in class $L$ is a line, since $L$ is primitive, and there is in fact no line passing through $x$ and intersecting $F$. Since any line is a pencil $\{V \mid V' \subset V \subset V''\}$, where $\operatorname{dim}(V')=n-k-1, \, \operatorname{dim}(V')=n-k+1$, we have that for such a line to intersect $F$ it is necessary that $V''$ contains $u_+$, but then $V''$ does not contain $u_-$ since it is isotropic, and, therefore, such a pencil would not pass through $x$.
\end{example}

\begin{remark}
    More generally, pairs of almost commuting operators in simple Lie groups were studied in \cite{BFM2002}. Combining their description \cite[Theorem 1.3]{BFM2002} together with the computation of \cite{CMP2009} one finds a great variety of examples of Hamiltonian diffeomorphisms for which the pair-of-pants product does not commute with swapping the inputs. 
\end{remark}

\section{Isotopies through commuting pairs}\label{section: isotopies-with-disjoint-supports}
\subsection{Obstruction to isotopies through commuting pairs.}
In this section, we make the following observation, which is the main source of detecting whether a pair of disjointly supported Hamiltonian diffeomorphisms can be \emph{trivialized} through a family of Hamiltonian diffeomorphisms with disjoint supports, or even through a family of commuting Hamiltonian diffeomorphisms.

\begin{proposition}\label{prop: obstruction for connecting with identity}
    Let $\varphi_H$ and $\varphi_G$ be two Hamiltonian diffeomorphisms such that $$\operatorname{supp}\varphi_H \cap \operatorname{supp}\varphi_G=\emptyset.$$
    Assume that the loop $\gamma=[\varphi_H^t, \varphi_G^t]$ represents a nontrivial element in $\pi_1(\operatorname{Ham}(M))$. Then there does not exist a path in the subset $$\operatorname{Disj} \subset\operatorname{Ham(M)^2}$$  of pairs of Hamiltonian diffeomorphisms with disjoint supports, connecting $(\varphi_H, \varphi_G)$ to $(\operatorname{id}, \operatorname{id})$. Moreover, such a path does not exist in the larger set 
    $\operatorname{Comm} \subset \operatorname{Ham}(M)^2$
    of commuting diffeomorphisms.
\end{proposition}
\begin{proof}
    Let $\psi_1^t$ and $\psi^s_2$ be any two paths of Hamiltonian diffeomorphisms such that $\psi_1^1=\varphi_H, \psi_2^1=\varphi_G$. Then there is a homotopy of loops:
    \begin{equation}
        [\psi_1^t, \psi_2^t] \simeq [\varphi_H^t, \varphi_G^t].
    \end{equation}
    First of all, it is immediate to see that
    \begin{equation}\label{eq: commutator-loop=computation}
        [\psi_1^t, \psi_2^t] \simeq [\psi_1^t, \varphi_G], \quad [\varphi_H^t, \varphi_G^t] \simeq [\varphi_H^t, \varphi_G].
    \end{equation}
    Next, let $K_t$ be some generating family for $\psi_1^t$, and there is a loop $\alpha^t$ in $Ham(M)$ such that $\varphi_{K_t}=\varphi_H^t\alpha^t$. Let us note that the loop $\alpha^t \varphi_G \alpha^{-t}$ is contractible. Applying this, we compute
    \begin{equation}
        [\psi_1^t, \varphi_G]=\varphi_H^t(\alpha^t \varphi_G\alpha^{-t})\varphi_H^{-t}\varphi_G^{-1} \simeq \varphi_H^t\varphi_G\varphi_H^{-t}\varphi_G^{-1}\simeq[\varphi_H^t, \varphi_G^t].
    \end{equation}

    On the other hand, if $(\psi_1^t, \psi_2^t) \in \operatorname{Comm}$ for all $t \in [0,1]$ then clearly $[\psi_1^t, \psi_2^t]$ is a trivial loop.
\end{proof}
\begin{remark}
    Essentially, this argument shows that the class of the commutator loop in $\pi_1(\operatorname{Ham}(M))$ depends only on the pair of Hamiltonian diffeomorphisms themselves. Alternatively, one can see it by considering the universal cover $\widetilde{\operatorname{Ham}}(M) \to \operatorname{Ham}(M)$ with the kernel being isomorphic to $\pi_1(\operatorname{Ham}(M))$. Since any discrete normal subgroup of a connected topological group is central, the endpoint of the lift $[\tilde{\psi}_1^t, \tilde{\psi}_2^t]$ of any given commutator loop does not change if one replaces either $\tilde{\psi}_1$ or $\tilde{\psi}_2$ with alternative paths. See \cite[Section 3]{FHP2007actionss2}, where similar arguments are discussed.
\end{remark}

\subsection{Hamiltonian diffeomorphisms with disjoint supports.}
Here we provide some constructions of Hamiltonian diffeomorphisms with disjoint supports not isotopic to a trivial pair through diffeomorphisms with disjoint supports. In all of these examples, the isotopy with disjoint supports is obstructed by Proposition~\ref{prop: obstruction for connecting with identity}.

We consider the symplectic manifold
\begin{gather}
    (M=S^2_x \times \mathbb{T}^2_{\theta, p_\theta} \times \mathbb{T}^2_{\psi, p_{\psi}}  , \quad \omega=\omega_{S^2}+d\theta \wedge dp_{\theta}+d\psi \wedge dp_{\psi}) ;\\
    \mathbb{T}^2_{\theta, p_\theta}=\mathbb{R}/\mathbb{Z} \times \mathbb{R}/A\mathbb{Z}, \, A>2\pi; \quad \mathbb{T}^2_{\psi, p_\psi}=\mathbb{R}/\mathbb{Z} \times \mathbb{R}/\mathbb{Z} \nonumber
\end{gather}
The main goal of this section is to prove the following
\begin{theorem}\label{theorem: existence of diffeo with disjoint supports not isotopic to identity}
    There exists a pair of Hamiltonian diffeomorphisms $(\varphi_H, \varphi_G) \in Ham(M)^{2}$ with disjoint supports which can not be connected to the trivial pair $(\operatorname{id}, \operatorname{id})$ through pairs of commuting Hamiltonian diffeomorphisms.
\end{theorem}

We start by describing two Hamiltonian diffeomorphisms $\varphi_H,\varphi_G \in \operatorname{Ham}(M)$ with disjoint supports.

Let $I_{p_\theta} \times I_{p_\psi} \subset \mathbb{T}^2_{p_\theta, p_\psi}$ be a rectangle such that lengths of its sides satisfy $|I_{p_\psi}|<1/2, \, \pi < |I_{p_\theta}| <A/2$. 
We consider a degree $1$ map
\begin{equation}
    \Pi \colon \mathbb{T}^2_{p_\theta, p_\psi} \to S^2
\end{equation}
supported in the rectangle $I_{p_\theta} \times I_{p_\psi}$ such that 
\begin{gather}
|\partial_{p_\theta}\Pi|<2 \label{eq: derivative condition}\\
    \Pi(\mathbb{T}^2_{p_\theta, p_\psi} \setminus I_{p_\theta} \times I_{p_\psi})\equiv e_z \in S^2,
\end{gather}
where $e_z$ is the unit vector on the positive $z$-axes, i.e.,  the north pole. The conditions on the size of the rectangle allow for such a map $\Pi$.

\smallskip
\emph{Constructing the Hamiltonian $H$.} 
We denote by $K_{v} \colon S^2 \to \R$ the Hamiltonian generating the $S^1$-family of rotations around $v\in S^2$, i.e., 
\begin{equation}
    K_{v}(x)=\tfrac{1}{2}\langle v, x \rangle, \quad x \in S^2 .
\end{equation}
We notice that $\varphi_H^t=R^{v}_{2\pi t}$, i.e.,  the rotation by angle $2\pi t$ around (the ray through) $v$. We denote by $e_z \in S^2$ the north pole.

\begin{figure}[h]
    \centering
    \includegraphics[width=0.7\linewidth]{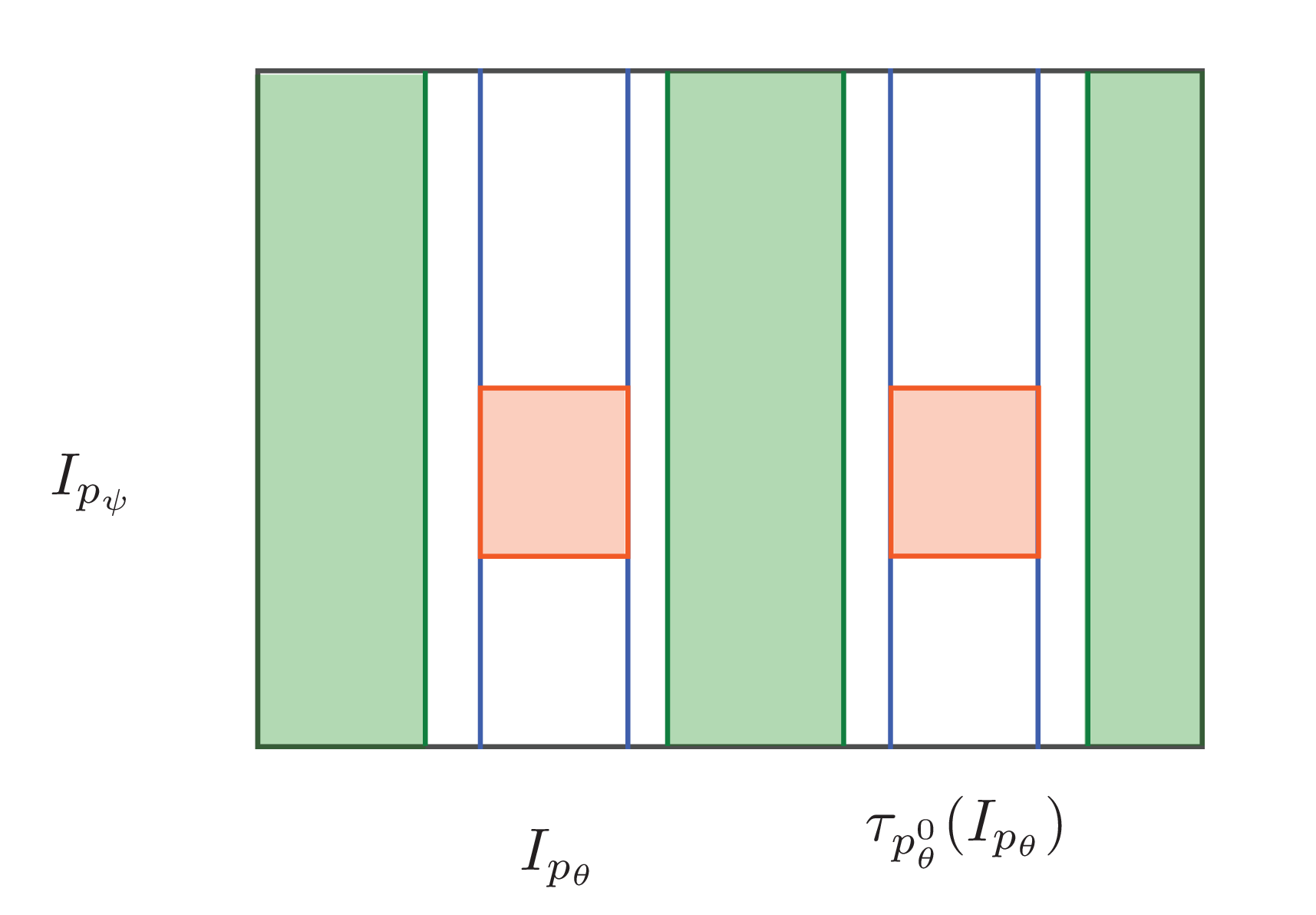}
    \caption{Here we illustrate projections of supports of diffeomorphisms $\varphi_H$ (two filled strips) and $\varphi_G$ (two filled squares), which are clearly disjoint. The function $\chi$ is constant on the complement of the support of $\varphi_H$. The map $\Pi$ maps the rectangle $I_{p_\theta} \times I_{p_\psi}$ onto $S^2\setminus \operatorname{pt}$ while sending its complement to the north pole.}
    \label{fig: support on torus}
\end{figure}

Let us also pick a bump function
\begin{equation}
    \chi \colon T^1_{p_\theta}=\R/A\Z \to [0,1], \quad \text{such that } \chi|_{I_{p_\theta}} \equiv 1, \, \chi|_{\tau_{p_\theta^0}(I_{p_\theta})}\equiv 0,
\end{equation}
where $p_\theta^0 \in T^1_{p_\theta}$ such that the translate $\tau_{p_\theta^0}(I_{p_\theta})$ does not intersect $I_{p_\theta}$, where we use the notation $\tau_{p_0}$ to denote the translation by $p_0$ in the $p_\theta$-coordinate. We also assume that $\chi$ is monotone on each of the two components of the complement of these two segments, and is constant in some small neighborhoods of these segments; see Figure~\ref{fig: support on torus}.

With these choices, we set
\begin{equation}
    H(x, \theta, p_\theta, \psi, p_\psi)=\chi(p_\theta) \cdot (K_{e_z}(x)+p_\theta),
\end{equation}
and its time-$t$ flow is given by
\begin{equation}
    \varphi_H^t(x, \theta, p_\theta, \psi,  p_\psi )=(R^{e_z}_{2\pi\chi(p_\theta)t}x, \theta+t[\chi'(p_\theta)p_\theta+\chi(p_\theta)+\chi'(p_\theta)K_{e_z}(x)], p_\theta, \psi, p_\psi).
\end{equation}
Let us note that here we use a specific lift of the $p_\theta$ coordinate on the complement of $\tau_{p_\theta^0}(I_{p_\theta})$.
In particular,
$$\varphi_H^t|_{p_\theta \in I_{p_\theta}}= (R_{2\pi t}^{e_z} \times \operatorname{Id}_{T_{\psi, p_\psi}^2} \times \tau^{\theta}_t), \quad \varphi_H^t|_{p_\theta \in T_{p_\theta^0}(I_{p_\theta})}=\operatorname{Id},$$
where $\tau^\theta_t$ denotes the translation in the $\theta$-coordinate by $t$.
Hence, for $\varphi_H=\varphi_H^{t=1}$ we have
\begin{equation}\label{eq: support for H}
    \operatorname{supp}(\varphi_H)\subset S^2 \times  \mathbb{T}^1_{\theta} \times (\mathbb{T}^1_{p_\theta}\setminus (I_{p_\theta} \cup \tau_{p_\theta^0}(I_{p_\theta})) \times \mathbb{T}^2_{\psi, p_\psi},
\end{equation}
see Figure~\ref{fig: support on torus}.

\smallskip
\emph{Constructing the Hamiltonian family $G_t$.}
We consider the function
\begin{gather}
    K_\Pi \colon M \to \mathbb{R}, \\
    (x, \theta, p_\theta, \psi, p_\psi  ) \mapsto \tfrac{1}{2} \langle \Pi(p_\theta, p_\psi),x \rangle, \nonumber
\end{gather}
which coincides with $K_{e_z}$ whenever $(p_\theta, p_\psi) \notin  I_{p_\theta} \times I_{p_\psi}$.

To explain our construction of $G$, we note that by~\eqref{eq: commutator-loop=computation} we have that the following two loops are homotopic
$$[\varphi_H^t, \varphi_G^t] \simeq [\varphi_H^t, \varphi_G]$$
whenever $[\varphi_H, \varphi_G]=\operatorname{Id}$. The latter loop is the product of $\varphi_H^t$ and the conjugate of $\varphi_H^{-t}$ by $\varphi_G$. Using the standard formula for conjugating a Hamiltonian diffeomorphism by a symplectomorphism, we get
\begin{equation}\label{eq: commutator-homotopy}
    [\varphi_H^t, \varphi_G^t] \simeq  \varphi_H^{t} \varphi_{H \circ \varphi_G^{-1}}^{-t}.
\end{equation}
The construction of $G$ below then guarantees that the latter loop is supported by points with $( p_\theta, p_\psi) \in   I_{\theta} \times I_{\psi}$, and is given by $\varphi_{K_{e_z}}^{t}  \circ\varphi_{K_\Pi}^{-t}$ on this rectangle, and hence
\begin{equation}\label{eq: actual-commutator-computation}
    [\varphi_H^t, \varphi_G^t] \simeq\varphi_{K_{e_z}}^{t}  \circ\varphi_{K_\Pi}^{-t} .
\end{equation}

We set $\tilde{G}$ to be a function defined on a small neighborhood of points with $p_\theta \in I_{p_\theta}$, defined by the formula
\begin{equation}
    \tilde{G}(x, \theta, p_\theta, \psi, p_\psi)=p_\theta+K_{\Pi}( p_\theta,p_\psi)(x).
\end{equation}
\begin{lemma}\label{lemma: symplectomorphism correction}
     There exists a symplectomorphism $\Phi$ of $M$ supported on points $$S^2 \times \mathbb{T}^2_{\theta, \psi}\times I_{p_\theta} \times I_{p_\psi}$$ which satisfies
\begin{equation}
    H \circ \Phi^{-1} \equiv \tilde{G}
\end{equation}
on the domain of $\tilde{G}$.
\end{lemma}

We postpone the proof of this lemma to finish the construction of $G$. We set
\begin{equation}
    \varphi_G=\Phi \circ \tau_{p_\theta^0} \circ \Phi^{-1} \circ \tau_{p_\theta^0}^{-1},
\end{equation}
whose Hamiltonian (time-dependent) function is $G_t= (\theta \circ \Phi -\theta) \circ \tau_{-tp_{\theta}^0} \circ \Phi^{-1}$. We then have
\begin{equation}
    \operatorname{supp}(\varphi_G) \subset S^2 \times \mathbb{T}^1_{\theta} \times (I_{p_\theta} \cup \tau_{p_\theta^0}(I_{p_\theta})) \times \mathbb{T}^1_{\psi} \times I_{p_\psi} 
\end{equation}
which is disjoint from $\operatorname{supp}(\varphi_H)$, see~\eqref{eq: support for H}. The claim surrounding~\eqref{eq: actual-commutator-computation} is immediately verified. 
\begin{proof}[Proof of Lemma~\ref{lemma: symplectomorphism correction}]
    Let us note that $\tilde{G}$ generates a circle action, and  by~\eqref{eq: derivative condition} along any orbit we have
    \begin{equation}\label{eq: monotonicity inequality}
        \frac{\partial (\theta \circ \varphi_{\tilde{G}}^t)}{\partial t}=1+\tfrac{1}{2}\langle \partial_{p_\theta}\Pi, x \circ \varphi_{\tilde{G}}^t \rangle >0,
    \end{equation}
    making $S_0=\{\theta=0\}$ into a slice of this $S^1$-action, which is also clearly a slice for the $S^1$-action corresponding to $H$. We first define $\Phi$ on the slice $S_0$ by 
    \begin{gather}
        \Phi(x, 0, p_\theta, \psi, p_\psi)=(x, 0, \tilde{p}_\theta, \psi, p_\psi), \text{ where }\tilde{p}_\theta \in \mathbb{T}_{p_\psi} \text{ is such that} \\
        p_\theta+K_{e_z}(x)=\tilde{p}_\theta+K_{\Pi}(\tilde{p}_\theta, p_\psi)(x). \label{eq: diffeo-condition}
    \end{gather}
    The uniqueness of such $\tilde{p}_\theta$ follows from the monotonicity of $\tilde{G}$ in the $p_\theta$-coordinate provided by~\eqref{eq: monotonicity inequality}, and the existence is straightforward. We extend $\Phi$ by requiring for any $y \in S_0$ 
    \begin{equation}\label{eq: defining Phi}
        \Phi(\varphi_H^t(y))=\varphi_{\tilde{G}}^t(\Phi(y)).
    \end{equation}
    
    Finally, we note that $\Phi$ is a symplectomorphism. Indeed, since along the slice we have $$\omega|_{\theta=0}=\omega_{S^2}+d\psi\wedge dp_{\psi}$$
    and $\Phi|_{\theta=0}$ only shifts the $p_\theta$-coordinate we clearly have that $\Phi|_{\theta=0}$ preserves $\omega$.
    At a point $\tilde{y}=\varphi_H^t(y)$ we  have a splitting
    \begin{equation}
        T_{\tilde{y}}M=\mathbb{R}X_H(\tilde{y}) \oplus d\varphi_H^t(T_yS_0).
    \end{equation}
    The defining relations~\eqref{eq: diffeo-condition} and ~\eqref{eq: defining Phi} imply
    \begin{gather}
        dH|_{S_0}=d\tilde{G}\circ d\Phi|_S; \quad  \Phi(X_H)=X_{\tilde{G}}\circ \Phi; \quad d \Phi_z \circ d\varphi_H^t (v)= d\varphi_{\tilde{G}}^t \circ d\Phi (v) \text{ for any }v\in T_yS_0.
    \end{gather}
    These properties are sufficient to obtain the following two streams of equalities, which hold for arbitrary $v, w \in T_yS_0$, and imply that $\Phi$ preserves $\omega$
    \begin{align}
        \Phi^*\omega(X_H, d \varphi_H^tv)=\omega(X_{\tilde{G}}, d\varphi_{\tilde{G}}^t \circ d\Phi (v))=d\tilde{G}(d\varphi_{\tilde{G}}^t \circ d\Phi (v))\\
        =d\tilde{G}\circ d\Phi (v)=dH(v)=dH(d\varphi_H^tv)=\omega(X_H,d\varphi_H^tv ); \\
        \Phi^*\omega(d \varphi_H^tv, d \varphi_H^tw)=\omega(d\varphi_{\tilde{G}}^t \circ d\Phi (v), d\varphi_{\tilde{G}}^t \circ d\Phi (w))=\omega(d\Phi v,d\Phi w)=\omega(v,w).
    \end{align}
\end{proof}

\begin{lemma}\label{lemma: seidel element of commutator loop example}
    For the loop $\gamma=[\varphi_H^t, \varphi_G^t]$ one has
    \begin{gather}
        \mathcal{S}(\gamma)=1_M-(a\cup b)q^{-2}T^{-1} \in QH^{\times}(M, \omega), \\
        a=\operatorname{PD}[S^2 \times \mathbb{T}^2_{\theta, \psi}], \quad b=\operatorname{PD}[\operatorname{pt} \times \mathbb{T}^4]. \nonumber
    \end{gather}
    In particular, the loop $\gamma$ is not contractible.
\end{lemma}
\begin{proof}
By~\eqref{eq: actual-commutator-computation} we have \begin{equation}
\mathcal{S}(\gamma)=\mathcal{S}(\varphi_{K_{e_z}}^t)*\mathcal{S}(\varphi_{K_\Pi}^t)^{-1}.
\end{equation}
    The computation of each of the Seidel elements in this product is a straightforward application of \cite[Theorem 1.9]{mcdufftolman}. Indeed, both functions $K_{\Pi}, K_{e_z} \colon M \to \mathbb{R}$ are normalized moment maps for these Hamiltonian $S^1$-actions on $M$.

    The preimage of the maximal value $K_{e_z}^{\max}=\tfrac{1}{2}$ under $K_{e_z}$ is
    $$F_{K_{e_z}}^{\max}=\{e_z\} \times \mathbb{T}^4,$$
    and the weight of this $S^1$-action on the normal bundle along $F_{K_{e_z}}^{\max}$ is equal to $m_{\max}=-1$ as it is controlled by the standard rotation action on $S^2$, see \cite[Example 2.6]{mcdufftolman}.
    Since $\operatorname{codim}(F_{K_{e_z}}^{\max})=2$, there are no lower-order terms in the formula given in 
    \cite[Theorem 1.9]{mcdufftolman} contributing to the computation and we get
    \begin{equation}
        \mathcal{S}(\varphi_{K_{e_z}}^t)=bq^{-1}T^{-1/2}.
    \end{equation}
    For $K_{\Pi}$ the preimage of the maximal value $K_{\Pi}^{\max}=\tfrac{1}{2}$ under $K_{\Pi}$ is 
    \begin{gather}
        F_{K_{\Pi}}^{\max}=\Gamma_{\Pi} \times \mathbb{T}^2_{\theta, \psi}, \text{ where} \\
        \Gamma_{\Pi}=\{(x, p_\theta, p_\psi) \in S^2 \times \mathbb{T}^2_{p_\theta, p_\psi} \mid x=\Pi(p_\theta, p_\psi)\}. \nonumber
    \end{gather}
   Since $\Gamma_\Pi$ is the graph of a degree $1$ map, we have the following relation on the homology level
   \begin{equation}
       \operatorname{PD}[F_{K_{\Pi}}^{\max}]=a+b,
   \end{equation}
   and therefore
   \begin{equation}
       \mathcal{S}(\varphi_{K_{\Pi}}^t)=(a+b)q^{-1}T^{-1/2}.
   \end{equation}
   The following identities, which are implied by the asphericity of $\mathbb{T}^4$ and the standard computation of quantum cohomology for $S^2$, imply the statement of the lemma
   \begin{equation}
       a*b=a\cup b, \quad b*b=1_Mq^2T.
   \end{equation}
\end{proof}
\begin{proof}[Proof of Theorem~\ref{theorem: existence of diffeo with disjoint supports not isotopic to identity}]
    It follows immediately from Lemma~\ref{lemma: seidel element of commutator loop example} together with Proposition~\ref{prop: obstruction for connecting with identity}.
\end{proof}

\begin{remark}
    We note that our construction can easily be upgraded by having more vertical strips in $T_{p_\theta}\times T_{p_\psi}$ where the function $\chi$ is constant, and by ``chaining'' intermediate strips through pairs of smaller rectangles where $\varphi_G$ is supported. One can also change the degree of the maps $\Pi_i$ on such rectangles. By varying these numbers, one can find pairs $\varphi_H$ and $\varphi_G$ with disjoint supports that are not detectable through the commutator loop, but which may serve as potential counterexamples to Question~\ref{question: with-vanishing-pi1} once the appropriate invariant is established.
\end{remark}

\begin{figure}[h]
    \centering
    \includegraphics[width=0.7\linewidth]{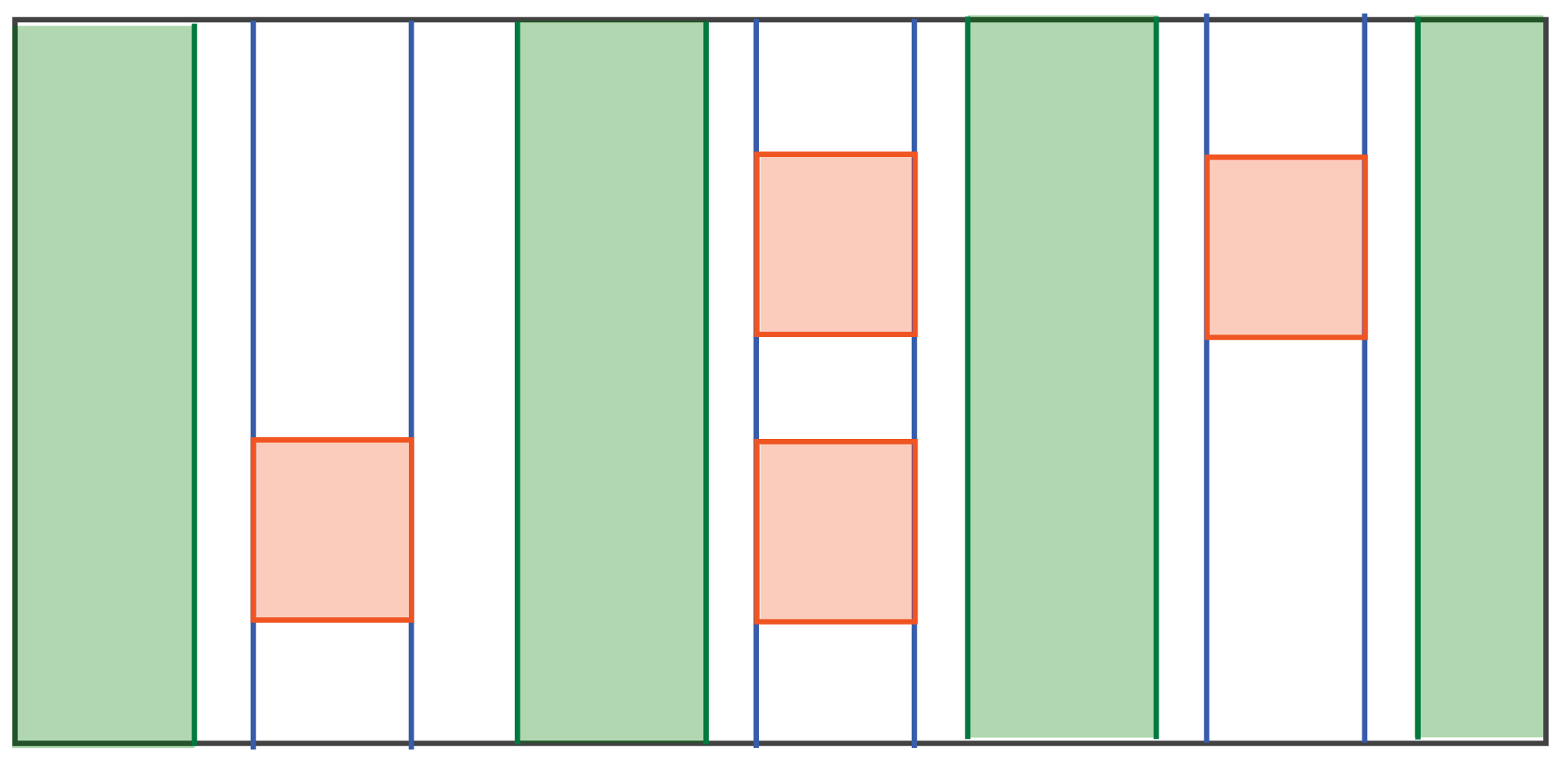}
    \caption{A depiction of the upgraded construction in the case of $3$ strips on which $\chi$ is supported.}
    \label{fig:placeholder}
\end{figure}
\begin{remark}
    We notice that the relevance of Theorem~\ref{theorem: measuring commutativity of pair-of-pants} here can be seen only after perturbing $H$ and $G$ to a pair of non-degenerate Hamiltonians $H'$ and $G'$, for which the commutativity may not hold. Nevertheless, there is a small Hamiltonian $K$ such that $\varphi_{H'}\varphi_{G'}=\varphi_K\varphi_{G'}\varphi_{H'}$ and the loop $\varphi_{H' \# G'}^t \circ \varphi_{K \# G' \# H'}^{-t}$ is clearly homotopic to $[\varphi_H^t, \varphi_G^t]$ whose Seidel element is not the identity, and pairs of pants products for $H'$ and $G'$ can still be compared using the continuation map associated with $K$.
\end{remark}
\printbibliography
\end{document}